\pdfoutput=1
\RequirePackage{amsthm}
\documentclass[pdflatex,sn-basic,Numbered]{sn-jnl}

\usepackage{amsmath,amssymb,amsfonts}
\usepackage{mathrsfs}
\usepackage{mathtools}
\usepackage{bm}
\usepackage{graphicx}
\usepackage{xcolor}
\usepackage{textcomp}
\usepackage{booktabs}
\usepackage{array}
\usepackage{multirow}
\usepackage{placeins}
\usepackage{manyfoot}
\usepackage[title]{appendix}
\usepackage{algorithm}
\usepackage{algorithmicx}
\usepackage{algpseudocode}
\usepackage[shortlabels]{enumitem}
\setlist[enumerate]{topsep=3pt,parsep=4pt,itemsep=-2pt,leftmargin=*,listparindent=0pt}

\theoremstyle{thmstyleone}
\newtheorem{theorem}{Theorem}
\newtheorem{proposition}[theorem]{Proposition}
\newtheorem{lemma}[theorem]{Lemma}
\newtheorem{corollary}[theorem]{Corollary}
\theoremstyle{thmstylethree}
\newtheorem{definition}[theorem]{Definition}

\theoremstyle{thmstyletwo}

\usepackage{etoolbox}
\makeatletter
\newcommand*{\result@minroom}{7\baselineskip}
\newcount\result@count
\newdimen\result@startroom
\newdimen\result@starttotal
\newcommand*{\result@before}{%
  \par
  \global\advance\result@count\@ne
  \dimen@\pagegoal \advance\dimen@-\pagetotal
  \@ifundefined{r@result@\the\result@count}%
    {\dimen@ii\maxdimen}%
    {\dimen@ii\expandafter\expandafter\expandafter
      \@car\csname r@result@\the\result@count\endcsname\@nil pt\relax}%
  \if@nobreak\else
    \ifdim\dimen@>\z@
      \ifdim\dimen@<\result@minroom
        \ifdim\dimen@ii>\dimen@
          \vfil\penalty-\@M
        \fi
      \fi
    \fi
  \fi
  \ifdim\pagegoal=\maxdimen
    \global\result@startroom\vsize
  \else
    \global\result@startroom\pagegoal
    \global\advance\result@startroom-\pagetotal
  \fi
  \global\result@starttotal\pagetotal
  \xdef\result@startpage{\the\c@page}}
\newcommand*{\result@after}{%
  \par
  \ifnum\c@page=\result@startpage\relax
    \dimen@\pagetotal \advance\dimen@-\result@starttotal
  \else
    \dimen@\result@startroom \advance\dimen@\pagetotal
  \fi
  \@tempcnta\dimen@ \divide\@tempcnta\@cclvi \divide\@tempcnta\@cclvi
  \if@filesw
    \immediate\write\@auxout
      {\string\newlabel{result@\the\result@count}{{\the\@tempcnta}{}}}%
  \fi}
\apptocmd{\@begintheorem}{\@beginparpenalty\@M\ignorespaces}{}{}
\AtBeginDocument{%
  \ifcsname\string\spiproof\endcsname
    \expandafter\apptocmd\csname\string\spiproof\endcsname
      {\@beginparpenalty\@M\ignorespaces}{}{}%
  \else
    \expandafter\apptocmd\csname\string\proof\endcsname
      {\@beginparpenalty\@M\ignorespaces}{}{}%
  \fi}
\@for\result@env:={theorem,proposition,lemma,corollary,definition}\do{%
  \expandafter\BeforeBeginEnvironment\expandafter{\result@env}{\result@before}%
  \expandafter\AtEndEnvironment\expandafter{\result@env}{\result@after}}
\makeatother

\providecommand{\R}{\mathbb{R}}

\newcommand{\tr}{\operatorname{tr}}
\newcommand{\diag}{\operatorname{diag}}
\newcommand{\lse}{\operatorname{lse}}

\newcommand{\conv}{\operatorname{conv}}

\newcommand{\silu}{\operatorname{SiLU}}
\newcommand{\gelu}{\operatorname{GELU}}

\newcommand{\Kexp}{\mathcal{K}_{\exp}}
\newcommand{\Kpsd}{\mathbb{S}_{+}}

\newcommand{\pstar}{p^{\star}}

\newcommand{\D}{\mathcal{D}}
\newcommand{\pos}[1]{\left(#1\right)_{+}}

\newcommand{\nuc}[1]{\left\|#1\right\|_{*}}

\newcommand{\shi}{s^{\mathrm{hi}}}
\newcommand{\slo}{s^{\mathrm{lo}}}
\newcommand{\ahi}{a^{\mathrm{hi}}}
\newcommand{\alo}{a^{\mathrm{lo}}}
\newcommand{\thi}{t^{\mathrm{hi}}}
\newcommand{\tlo}{t^{\mathrm{lo}}}
\newcommand{\tauhi}{\tau^{\mathrm{hi}}}
\newcommand{\taulo}{\tau^{\mathrm{lo}}}
\newcommand{\vhi}{v^{\mathrm{hi}}}
\newcommand{\vlo}{v^{\mathrm{lo}}}
\newcommand{\rlo}{r^{\mathrm{lo}}}

\newcommand{\KN}{\operatorname{KN}}

\newcommand{\st}{\mathop{\textup{s.t.}}\nolimits}
\newcommand{\Naff}{\mathcal{N}_{\mathrm{aff}}}
\newcommand{\Nquad}{\mathcal{N}_{\mathrm{quad}}}
\newcommand{\Nsoft}{\mathcal{N}_{\mathrm{soft}}}
\newcommand{\Nroot}{\mathcal{N}_{\mathrm{root}}}
\newcommand{\Ndiv}{\mathcal{N}_{\mathrm{div}}}
\newcommand{\Nuni}{\mathcal{N}_{\mathrm{uni}}}
\newcommand{\Nkink}{\mathcal{N}_{\mathrm{kink}}}
\newcommand{\xlo}{x^{\mathrm{lo}}}
\newcommand{\xhi}{x^{\mathrm{hi}}}
\newcommand{\Rc}{\mathcal{R}}

\newcommand{\rc}{r^{\mathrm{c}}}

\newcommand{\pa}{\pi}

\begin{document}
\relpenalty=10000
\binoppenalty=10000

\title[Conic Programming for Transformer Certification]{Conic Programming for Transformer Certification}

\author*[1]{\fnm{Masoud} \sur{Ataei}}\email{masoud.ataei@utoronto.ca}

\affil*[1]{\orgdiv{Department of Mathematical and Computational Sciences},\\ \orgname{University of Toronto}}

\abstract{A transformer is certified when a quantity read from its output is provably bounded over all admissible perturbations of its inputs. Existing verifiers for transformers propagate bounds operation by operation and do not say how far the resulting bound on this quantity lies from the worst case. A failed certificate, therefore, cannot distinguish a fragile model from a loose verifier. This paper develops an accuracy theory for conic certificates of transformers of any depth, written as networks of softmax, quadratic and normalization relations. We prove that one moment relaxation of the whole network, a semidefinite program with exponential cones for the softmax, has a gap of second order in the perturbation radius through any depth. The constant of this gap is a sum of local defects weighted by adjoint sensitivities, and it equals the value of a semidefinite program at the nominal point, a value that is the same for every interval method that is exact to first order and explicit for one attention head. At any radius, the network evaluated at the solution of the relaxation bounds the gap, tightly to second order. Sparse relaxations that make whole layers tractable keep this order. On synthetic networks and on attention layers of GPT-2 small, the measured orders are those predicted, and with a fixed query, the joint relaxations of three GPT-2 layers lie within a third of a percent of their constants at small radii.}


\maketitle
\clearpage

\section{Introduction}\label{sec:intro}

Small, deliberately chosen changes of the input can redirect the computation of a transformer~\citep{vaswani2017attention,szegedy2014intriguing,goodfellow2015explaining,zou2023universal}, and no finite set of tests can rule them out. A certificate, by contrast, rules out every such change within a prescribed set of inputs. It bounds a quantity read from the model, such as a logit margin, by a number that holds for every admissible input, and it is informative when its excess over the worst case is small. The verifiers built for whole transformers propagate linear bounds or zonotopes through the operations of each block~\citep{shi2020robustness,bonaert2021fast}. They are sound and can be fast, but they say nothing about how far their bounds lie from the worst case. A failed certificate, therefore, leaves open whether the model is fragile or the verifier is merely loose.

Methods for certification fall into two families. The first family, bound propagation and abstract interpretation, relaxes one operation at a time and composes the relaxations~\citep{zhang2018efficient,xu2020automatic,singh2019abstract}. It scales to large networks, and the verifiers above belong to it, but it adds up the errors of the operations. The second family, moment relaxations, lifts a whole polynomial problem into one semidefinite program~\citep{shor1987quadratic,lasserre2001global}, and the exponential cone extends it to exponentials~\citep{chandrasekaran2017relative}. It keeps the correlations between the operations, and the question is how accurate it is.

This paper develops an accuracy theory for conic certificates of transformers. A transformer of any depth is written as a network of softmax, quadratic and normalization relations, and every hidden quantity is lifted into one matrix of first and second moments. The resulting convex program gives a certificate whose distance from the worst case has, as the perturbation radius tends to zero, an order and a leading constant computed from the instance before any optimization. We prove, moreover, that the network evaluated at the solution bounds this distance at any fixed radius, tightly to second order. To the best of our knowledge, this is the first accuracy theory for certificates of networks that compose attention with normalizations and perceptrons.

The central result of this paper is that the coupled relaxation, which lifts every node into one moment matrix, has a gap of second order through any depth. Its constant is a sum over the nodes of a local defect times an adjoint sensitivity, and the result holds with any certified intervals whose widths shrink in proportion to the radius, such as those of interval arithmetic.

The exact second-order constant of each relaxation, in turn, is the value at the nominal point of a semidefinite program, which we call the limit program, and it is the same for every interval method that is exact to first order. For one attention head, this constant is explicit. The same analysis shows that the optimal points of the relaxation concentrate at the maximizer of the linearized specification, which is why the network evaluated at the solution bounds the gap so tightly. Sparse relaxations, which make whole layers tractable, remain of second order when their cliques contain each relation, and the limit program gives their constant as well.

The experiments test the theory on synthetic networks and on attention layers of GPT-2 small~\citep{radford2019language}, and the measured orders are those predicted. With a fixed query, the joint relaxations of three whole layers stay within a third of a percent of their constants, which are computed before any solve, at small radii.

The closest prior work concerns one attention head. \citet{ataei2026conic} shows that certifying such a head is NP-hard as soon as the query and a key vary jointly in boxes, already for two tokens, and hard to approximate once the attention logits can move by a constant amount. For a head with fixed weights, tokens in convex sets and a linear specification, the same work shows that a moment relaxation has a gap of second order in the radius, attained on a head with two keys, and that relaxations which bound one operation at a time pay the trace of the curvature of the specification where a joint relaxation pays its largest eigenvalue. The present paper extends the theory to networks with several heads per layer, normalizations, perceptrons, residual connections and depth.

To place the present work in context, we review what the main approaches to certification say about accuracy. Certification is mature for networks of rectifiers. Complete methods decide it by satisfiability modulo theories or mixed-integer programming~\citep{katz2017reluplex,tjeng2019evaluating}, a problem that is NP-complete~\citep{katz2017reluplex}, and branch and bound extends them to larger networks~\citep{wang2021beta}. For smooth activations, exact verification is tied to an open problem of Tarski, and its approximate form is NP-complete~\citep{isac2023dnn}. Incomplete methods, by contrast, relax the problem by linear programming~\citep{wong2018provable} or by bound propagation~\citep{gowal2019scalable,zhang2018efficient}, and the limits of relaxing one neuron at a time are well understood~\citep{salman2019convex}. For transformers, several works tighten the bounds on the dot products and the softmax~\citep{wei2023convex,zhang2024galileo,huang2026parameterized,liu2026precise}. \citet{rezazadeh2026vertex} show that the tightest bound that score intervals alone allow is attained at a vertex, mixed-integer programming finds the exact worst case of sparsemax attention~\citep{liao2023transformers}, and Lipschitz analyses bound the sensitivity of attention~\citep{kim2021lipschitz,havens2024finegrained}. None of these works, however, states the order or the constant of the gap between its bounds and the worst case. In the present paper, linear bound propagation is one source of certified intervals, and away from kinks its intervals are exact to first order, so they give the constant of exact intervals.

Closer to the present approach, semidefinite relaxations certify networks of rectifiers~\citep{raghunathan2018semidefinite,dathathri2020enabling,batten2021efficient,lan2022tight} and bound their Lipschitz constants~\citep{fazlyab2019efficient}. They can be tight for one hidden layer and are typically loose for deeper networks~\citep{zhang2020tightness}. Certificates based on curvature~\citep{sinha2018certifying,singla2020second} are exact at small radii, but they need a certified bound on the curvature of the whole network, which multiplies derivative bounds along its paths. \citet{cifuentes2022local} show that a semidefinite relaxation that is exact at a problem stays exact under small perturbations of its data, under nondegeneracy conditions. The relaxations of this paper are exact at radius zero, yet on the head with two keys their gap is of exact second order. What these literatures do not offer, however, is an accuracy theory for composed networks with attention, one that states the order and the constant of the gap and needs no global bound on the curvature. This paper develops it, adding an accuracy statement to the classical tools on which it builds, namely products of constraints~\citep{mccormick1976computability,sherali1990hierarchy}, reverse-mode differentiation~\citep{griewank2008evaluating} and chordal sparsity~\citep{grone1984positive,fukuda2001exploiting,waki2006sums}.

The remainder of the paper is organized as follows. Section~\ref{sec:foundations} defines softmax--polynomial networks, the certification problem and its moment relaxations, and Section~\ref{sec:certificates} proves that the coupled relaxation is of second order through depth. Section~\ref{sec:constant} computes the second-order constant through the limit program, and Section~\ref{sec:computation} treats sparse relaxations, intervals and safe values. Section~\ref{sec:experiments} presents the experiments, Section~\ref{sec:conclusion} provides concluding remarks, and Appendix~\ref{app:proofs} collects the proofs.

\clearpage

\section{Foundations}\label{sec:foundations}

The analysis of this paper rests on one class of computation graphs, on the certification problem posed on them and on the moment relaxations of that problem. This section defines softmax--polynomial networks and shows that they cover the components of modern transformers. It, then, states the certification problem, gives it an equivalent form in which every relation is quadratic except the exponentials inside the softmax, and introduces the head with two keys that serves as a running example. It describes the lifting by which moment relaxations replace products of variables by the entries of one moment matrix, and it closes with the quantities that govern the accuracy of the certificates, namely certified intervals, secant gaps and adjoints, all of which are computed before any optimization.

Throughout the paper, $\|\cdot\|$ denotes the Euclidean norm of vectors and the spectral norm of matrices, $\|\cdot\|_F$ the Frobenius norm and $\nuc{\cdot}$ the nuclear norm. The vector $\mathbf 1$ has all entries equal to one, $e_j$ is the $j$th standard basis vector, and $\lambda_{\max}(H)_+=\max\{\lambda_{\max}(H),0\}$ for a symmetric matrix $H$. The softmax, the log-sum-exp function, the positive part and the trace inner product are, respectively,
\begin{equation*}
  \sigma_j(s)=\frac{e^{s_j}}{\sum_le^{s_l}},
  \quad
  \lse(s)=\log\sum_le^{s_l},
  \quad
  \pos{x}=\max\{x,0\},
  \quad
  \langle A,B\rangle=\tr(A^\top B),
\end{equation*}
and the logistic function is $x\mapsto\sigma_1(x,0)=(1+e^{-x})^{-1}$.

A transformer block with normalization before each sublayer maps the residual stream $x=(x_1,\dots,x_n)$ to
\begin{equation*}
  x'_i=x_i+\sum_{h=1}^{H}W_O^{h}\sum_{j\le i}a^{h,i}_j\,v^{h}_j,
  \qquad
  x''_i=x'_i+\mathrm{MLP}\bigl(\mathrm{Norm}_2(x'_i)\bigr),
\end{equation*}
where $a^{h,i}=\sigma(s^{h,i})$ is the pattern of head $h$ at query position $i$, the scores $s^{h,i}_j$ are bilinear in the queries and keys, and the queries, keys and values are affine in the normalized tokens $\mathrm{Norm}_1(x_j)$. Modern blocks add layer or root-mean-square normalization~\citep{ba2016layer,zhang2019root}, also of queries and keys~\citep{dehghani2023scaling}, rotary embeddings~\citep{su2024roformer}, attention sinks~\citep{xiao2024efficient}, grouped keys and values~\citep{ainslie2023gqa}, smooth activations~\citep{hendrycks2016gaussian,elfwing2018sigmoid}, gated perceptrons~\citep{shazeer2020glu,touvron2023llama} and mixtures of experts~\citep{shazeer2017outrageously,fedus2022switch,jiang2024mixtral}. Yet all of them fit one class of computation graphs, whose nodes have a few algebraic types, so that a relaxation can treat each type by its own constraint and an analysis can bound the error of each node separately.

\begin{definition}[Softmax--polynomial network]\label{def:spn}
A \emph{softmax--polynomial network} on an input $\delta\in\R^{r_0}$ is a directed acyclic graph with nodes $0,\dots,K$ in topological order, in which node $0$ carries the input $v_0=\delta$ and every node $k\ge1$ carries the value $v_k=f_k(v_{\pa(k)})\in\R^{m_k}$ of its parents $\pa(k)\subseteq\{0,\dots,k-1\}$, with $f_k$ of one of the following types.
\begin{enumerate}[label=\normalfont(\alph*), leftmargin=*]
\item An \emph{affine} node computes $f_k(x)=A_kx+b_k$.
\item A \emph{quadratic} node computes, with symmetric matrices $Q_{k,i}$, the coordinates
\begin{equation*}
  f_{k,i}(x)=x^\top Q_{k,i}x+q_{k,i}^\top x+c_{k,i},\qquad i=1,\dots,m_k .
\end{equation*}
\item A \emph{softmax} node computes the \emph{pattern} $f_k(s)=\sigma(s)$ of its \emph{scores} $s$, indexed by the \emph{keys} $j\in J_k=\{1,\dots,m_k\}$.
\item A \emph{root} node computes, with an orthogonal projection $P_k$ and numbers $d_k\ge1$ and $\epsilon_k\ge0$,
\begin{equation*}
  f_k(y)=\bigl(\|P_ky\|^{2}/d_k+\epsilon_k\bigr)^{1/2}.
\end{equation*}
\item A \emph{division} node computes $f_k(y,r)=P_{k'}y/r$ from the value $r$ of a root node $k'$ and from the stacked value $y$ of the parents of $k'$.
\item A \emph{smooth univariate} node applies a three times continuously differentiable function $\psi_k$ to every coordinate.
\item A \emph{kink} applies a coordinatewise piecewise affine map, such as the rectifier or a clamp, or a \emph{selection}, such as the choice of the largest router logits.
\end{enumerate}
The last node computes the \emph{specification} $\varphi(\delta)=v_K(\delta)\in\R$. The sets of nodes of the types (a) to (g) are $\Naff$, $\Nquad$, $\Nsoft$, $\Nroot$, $\Ndiv$, $\Nuni$ and $\Nkink$, respectively.
\end{definition}

Apart from affine nodes and kinks, each type is the simplest algebraic form of one nonlinearity of a transformer, namely a product of two quantities, a softmax, a square root inside a normalization, a division by it or a smooth coordinatewise function. Quadratic nodes suffice for every polynomial, since products of higher degree are formed by chains of them, and the topological order makes the execution and the reverse-mode derivatives of the network well defined. The network is \emph{defined} at an input when every root node is positive there. The simplest network that contains attention is a single head, and it already contains both products that make attention nonconvex.

\begin{definition}[Single head]\label{def:head}
Let $J$ be a finite set of tokens with a query $i\in J$, and let the tokens be $z_j=\bar z_j+B_ju_j$, $j\in J$, with $\bar z_j\in\R^{d}$, $B_j\in\R^{d\times r_j}$ and perturbations $\|u_j\|\le\rho_j$. Let $M\in\R^{d\times d}$, $N\in\R^{d'\times d}$ and $c\in\R^{d'}$. The \emph{single head} is the network with input $\delta=(u_j)_{j\in J}$, scores $s_j=z_i^\top Mz_j$, pattern $a=\sigma(s)$ and specification
\begin{equation*}
  o=\sum_{j\in J}a_j\,h_j(z_j),
  \qquad
  h_j(z_j)=c^\top Nz_j,
\end{equation*}
in which $h_j(z_j)$ is the \emph{value} of token $j$. A token with $r_j=0$ is \emph{fixed}.
\end{definition}

The two products are the bilinear score of the query with each key and the product of each weight with its value. The output is quadratic in the pattern and the input, and the scores are quadratic in the input, or affine when the query is fixed, in which case only the second product remains. The other components of a transformer reduce to the same types of nodes, as the following proposition shows.

\begin{proposition}[Transformer components]\label{prop:components}
Let $\mathcal T$ be the class of softmax--polynomial networks whose only kinks are selections. Then, the following hold.
\begin{enumerate}[label=\normalfont(\roman*), leftmargin=*]
\item Multi-head attention with causal masks, sliding windows, rotary embeddings, attention sinks and grouped keys and values, and mixtures of experts, whose choice of experts is a selection, are computed by networks in $\mathcal T$.
\item Layer normalization, root-mean-square normalization and the normalization of queries and keys are each computed by a root node, a division node and an affine node.
\item The logistic function, the hyperbolic tangent, the sigmoid linear unit and the tanh form of the Gaussian error linear unit are computed by a softmax node over two keys and by quadratic nodes, through the identities
\begin{equation}\label{eq:sigmoids}
\begin{gathered}
  \tanh(x)=2\sigma_1(2x,0)-1,\qquad \silu(x)=x\,\sigma_1(x,0),\\
  \gelu_{\tanh}(x)=x\,\sigma_1\bigl(\kappa(x),0\bigr),\qquad \kappa(x)=c_1x+c_2x^{3},
\end{gathered}
\end{equation}
where $c_1=2\sqrt{2/\pi}$ and $c_2=0.044715\,c_1$, and the gated perceptrons
\begin{equation*}
  W_2\bigl(\phi(W_1x+b_1)\odot(W_3x+b_3)\bigr),
  \qquad
  \phi\in\{\silu,\gelu_{\tanh}\},
\end{equation*}
are computed by these units and one quadratic node.
\item Residual connections, the final normalization, the unembedding and logit margins are computed by affine nodes and the nodes of part~(ii), and log-probabilities by the log-attention of a softmax node over the vocabulary.
\end{enumerate}
\end{proposition}

The proof is given in Appendix~\ref{app:proofs}. Rotary embeddings enter through key-dependent score matrices. With the query $q_i=W_Qz_i+b_Q$, the key $k_j=W_Kz_j+b_K$, the rotation $R_i$ of position $i$ and the scale $\gamma$, the score $\gamma\,q_i^\top R_i^\top R_jk_j$ is the sum of an affine function of $(z_i,z_j)$ and of $z_i^\top M_jz_j$, with the key-dependent score matrix
\begin{equation*}
  M_j=\gamma W_Q^\top R_i^\top R_jW_K .
\end{equation*}
Each head and query position contributes quadratic score nodes, one softmax node and one quadratic output node, and once the router has chosen, an expert layer contributes a softmax gate and a quadratic output node. The logistic function is a softmax over the scores $x$ and $0$, so every gated unit is an attention head with two keys, and the Gaussian error linear unit written with the error function is a smooth univariate node. Away from kinks and smooth univariate nodes, therefore, every relation between the values of a network is quadratic, except the exponentials inside the softmax. Certifying a transformer is, thus, reduced to a problem with quadratic relations and exponentials, the two kinds of relations that semidefinite and exponential cones relax.

Executing the network from an input $\delta$ gives the values $v_k(\delta)$, and the \emph{nominal execution} is the one at $\delta=0$. The \emph{admissible set} $\D$ is a ball, a product of balls over blocks $\delta=(\delta_1,\dots,\delta_m)$, such as one block per perturbed token, or a box,
\begin{equation*}
  \bigl\{\delta:\ \|\delta\|\le\rho\bigr\},
  \qquad
  \bigl\{\delta:\ \|\delta_j\|\le\rho_j,\ j=1,\dots,m\bigr\},
  \qquad
  \bigl\{\delta:\ |\delta_i|\le\omega_i,\ i=1,\dots,r_0\bigr\},
\end{equation*}
respectively, with $\rho_j=\rho\hat\rho_j$ and $\omega_i=\rho\hat\omega_i$ for fixed positive $\hat\rho_j$ and $\hat\omega_i$, and with the circumradius $\bar\rho=\max_{\delta\in\D}\|\delta\|$. Throughout, the network is defined on $\D$. Certification asks for the largest value that the specification takes over this set.

\begin{definition}[Certification problem]\label{def:cert}
The \emph{certification problem} asks for the worst case of the specification,
\begin{equation*}
  \pstar=\max\bigl\{\varphi(\delta):\ \delta\in\D\bigr\}.
\end{equation*}
A \emph{certificate} is a number $r\ge\pstar$ returned by a procedure that is valid on every instance. Its \emph{gap} is $r-\pstar$, and it is of \emph{order} $q$ if the gap is $O(\rho^{q})$ as $\rho\to0$.
\end{definition}

Without selections, the maximum is attained, and with selections it is read as a supremum. Over a set of radius $\rho$, the specification ranges over an interval of length of order $\rho$ when its nominal gradient does not vanish. A gap of first order is, then, a fixed share of this range, whereas gaps of second and third order become negligible against it, and the radius up to which a certificate stays within $\varepsilon$ of the worst case scales like $\varepsilon$, $\varepsilon^{1/2}$ and $\varepsilon^{1/3}$, respectively. The order and the leading constant of the gap are, thus, the natural measures of the accuracy of a certificate at small radii, and this paper determines both for moment relaxations.

Throughout the paper, the symbols attached to a node leave its index implicit. The argument of a quadratic, smooth univariate or kink node is $x=v_{\pa(k)}$. At a softmax node, the scores are $s=v_{\pa(k)}$ and the pattern is $a=v_k$, and the node carries a \emph{normalizer} $\tau\in\R$ and \emph{log-attentions} $t\in\R^{J_k}$. At a root node, the argument is $y=v_{\pa(k)}$ and the value is $r=v_k$, with $P=P_k$, $d=d_k$ and $\epsilon=\epsilon_k$, and at a division node, the value is $\hat z=v_k$, while $r$, $y$ and $P$ are those of the root node $k'$ by which it divides. A relation written with these symbols names its node only through its index set, and it stands for one copy at every node of that set, with the index of that node on each symbol. For instance, $t=s-\tau\mathbf 1$ for $k\in\Nsoft$ stands for $t_k=s_k-\tau_k\mathbf 1$ at every softmax node $k$, and $r\hat z=Py$ for $k\in\Ndiv$ stands for $r_{k'}\hat z_k=P_{k'}y_{k'}$ at every division node $k$.

Relaxations act on an algebraic description of the problem rather than on its computation graph. Away from kinks and smooth univariate nodes, the problem has an equivalent form in which every relation is quadratic, except one exponential for each attention weight, obtained by writing each weight as the exponential of its score minus a normalizer.

\begin{lemma}[Reformulation]\label{lem:reform}
Let the network have no kinks and no smooth univariate nodes. Then, the program
\begin{alignat*}{2}
  &\max_{\mathclap{v,\,\tau,\,t}}\quad&&v_K\\*
  &\st&&v_0\in\D,\quad v_k=f_k\bigl(v_{\pa(k)}\bigr),\quad k\in\Naff\cup\Nquad,\tag{E1}\label{eq:E1}\\*
  &&&t=s-\tau\mathbf 1,\quad a_j=e^{t_j},\quad \textstyle\sum_{l\in J_k}a_l=1,\quad j\in J_k,\ k\in\Nsoft,\tag{E2}\label{eq:E2}\\*
  &&&r^{2}=\|Py\|^{2}/d+\epsilon,\quad r>0,\quad k\in\Nroot,\tag{E3}\label{eq:E3}\\*
  &&&r\hat z=Py,\quad k\in\Ndiv,\tag{E4}\label{eq:E4}
\end{alignat*}
has the value $\pstar$, and its feasible points are the executions from admissible inputs, completed at every softmax node by $\tau=\lse(s)$ and $t=s-\tau\mathbf 1$.
\end{lemma}

The proof is given in Appendix~\ref{app:proofs}. Except for the admissibility of the input and the signs of the roots, the constraints~\eqref{eq:E1}, \eqref{eq:E3} and~\eqref{eq:E4} are polynomial equations of degree at most two, and the moment relaxations treat them and the exponentials by different means. The normalizer and the log-attentions are not needed to evaluate the network, but they make each weight the exponential of an affine expression of the variables, which a convex cone can enclose from below and a secant from above. One instance recurs in the paper.

Let the two-key head be the single head with the data
\begin{equation}\label{eq:twokey}
\begin{gathered}
  z_1=e_2+\delta_1e_3+\delta_2e_4,\qquad z_2=e_1,\qquad i=2,\\
  M=\lambda\,e_1e_3^\top,\qquad N=-e_1(e_1+2e_4)^\top,\qquad c=e_1,
\end{gathered}
\end{equation}
with tokens in $\R^{4}$, $\lambda>0$ and the input $\delta=u_1\in\R^{2}$ in the disc $\|\delta\|\le\rho$. The query $z_2$ is fixed and is also the second key. The scores are $s_1=\lambda\delta_1$ and $s_2=0$, the values are $h_1=-2\delta_2$ and $h_2=-1$, and the specification is
\begin{equation*}
  \varphi(\delta)=-1+\sigma_1(\lambda\delta_1,0)\,(1-2\delta_2).
\end{equation*}
At the nominal point, the pattern is $(\tfrac12,\tfrac12)$, and the gradient and the Hessian of the specification are, respectively,
\begin{equation*}
  g=\bigl(\tfrac14\lambda,\,-1\bigr),
  \qquad
  H_0=-\tfrac12\lambda\,(e_1e_2^\top+e_2e_1^\top).
\end{equation*}
Taylor's theorem places the worst case within $O(\rho^{2})$ of $\rho g/\|g\|$ and gives
\begin{equation*}
  \pstar=-\frac12+\rho\Bigl(1+\frac{\lambda^{2}}{16}\Bigr)^{1/2}+\frac{2\lambda^{2}}{16+\lambda^{2}}\,\rho^{2}+O(\rho^{3}),
\end{equation*}
where the coefficient of $\rho^{2}$ is $\tfrac12g^\top H_0g/\|g\|^{2}$. Small as it is, the example has a varying weight and a varying value, and every quantity of the theory can be computed on it in closed form.

The certificates of this paper are values of conic programs over the nonnegative orthant, the second-order cone, the cone $\Kpsd$ of positive semidefinite matrices and the exponential cone
\begin{equation*}
  \Kexp=\operatorname{cl}\bigl\{(x_1,x_2,x_3)\in\R^{3}:\ x_2>0,\ x_1\ge x_2e^{x_3/x_2}\bigr\},
\end{equation*}
in which $(a,1,t)\in\Kexp$ states $a\ge e^{t}$~\citep{bental2001lectures,chandrasekaran2017relative}. Nonconvex relations are relaxed by \emph{lifting}. The coordinates of the nodes that are not affine are the \emph{lifted scalars} $w_1,\dots,w_L$, which form with the input the \emph{lifted vector} $\xi=(\delta,w)$, and the value of every node is an affine function of $\xi$. A relaxation replaces $\xi$ by first moments $\bar\xi$ and $\xi\xi^\top$ by a symmetric matrix $Y$, which form the \emph{moment matrix} and the \emph{covariance}
\begin{equation*}
  X=\begin{pmatrix}1&\bar\xi^\top\\ \bar\xi&Y\end{pmatrix},
  \qquad
  \Sigma=Y-\bar\xi\bar\xi^\top ,
\end{equation*}
and $X\in\Kpsd$ if and only if $\Sigma\in\Kpsd$. For affine expressions $x=A\xi+\alpha$ and $y=B\xi+\beta$, the first moment, the covariance block and the lifted product are, respectively,
\begin{equation*}
  \bar x=A\bar\xi+\alpha,
  \qquad
  \Sigma[x,y]=A\Sigma B^\top,
  \qquad
  Y[x,y]=\bar x\bar y^\top+\Sigma[x,y],
\end{equation*}
and $Y[x,y]=xy^\top$ at the moment matrix $(1,\xi^\top)^\top(1,\xi^\top)$ of a point. A quadratic expression $q(x)=x^\top Qx+q^\top x+c$ is lifted to
\begin{equation}\label{eq:liftq}
  \overline{q}=\bigl\langle Q,Y[x,x]\bigr\rangle+q^\top\bar x+c=q(\bar x)+\bigl\langle Q,\Sigma[x,x]\bigr\rangle ,
\end{equation}
which is linear in $X$ and equals $q(x)$ at the moment matrix of a point. This lifting is due to \citet{shor1987quadratic} and forms the first level of the hierarchy of \citet{lasserre2001global}. A lifted quadratic exceeds the quadratic of the first moments by the covariance that the relaxation allows, and the identity~\eqref{eq:liftq} is the source of every defect in this paper.

The moment matrix can also be read in terms of a head. In the notation of attention, the single head of Definition~\ref{def:head} has $M=W_Q^\top W_K/\sqrt{d_h}$, where $d_h$ is the dimension of the keys, and $N=W_OW_V$, with the biases absorbed by a unit coordinate of every token, and it reads a token only through its query, key and value. Write $\mathrm{q}=W_Qz_i$ for the query and $\mathrm{k}_j=W_Kz_j$ and $\mathrm{v}_j=W_Vz_j$ for the keys and values, stack the keys, the values and the weights into $\mathrm{k}$, $\mathrm{v}$ and $a$, and let $T$ be the matrix of the affine map that sends $(1,\xi)$ to $(1,\mathrm{q},\mathrm{k},\mathrm{v},a)$. The matrix $TXT^\top$ is, then, the moment matrix
\begin{equation*}
  \begin{pmatrix}
    1&\bar{\mathrm{q}}^\top&\bar{\mathrm{k}}^\top&\bar{\mathrm{v}}^\top&\bar a^\top\\
    \bar{\mathrm{q}}&Y[\mathrm{q},\mathrm{q}]&Y[\mathrm{q},\mathrm{k}]&Y[\mathrm{q},\mathrm{v}]&Y[\mathrm{q},a]\\
    \bar{\mathrm{k}}&Y[\mathrm{k},\mathrm{q}]&Y[\mathrm{k},\mathrm{k}]&Y[\mathrm{k},\mathrm{v}]&Y[\mathrm{k},a]\\
    \bar{\mathrm{v}}&Y[\mathrm{v},\mathrm{q}]&Y[\mathrm{v},\mathrm{k}]&Y[\mathrm{v},\mathrm{v}]&Y[\mathrm{v},a]\\
    \bar a&Y[a,\mathrm{q}]&Y[a,\mathrm{k}]&Y[a,\mathrm{v}]&Y[a,a]
  \end{pmatrix}
\end{equation*}
of these quantities, in which, as in $X$, bars denote first moments and each block stands for a product. The block $Y[\mathrm{q},\mathrm{k}_j]$ stands for $\mathrm{q}\mathrm{k}_j^\top$, and $Y[\mathrm{v}_j,a_j]$ for $a_j\mathrm{v}_j$. The lifted score of key $j$ is, therefore, $\tr Y[\mathrm{q},\mathrm{k}_j]/\sqrt{d_h}$, and the lifted specification is $\sum_j(W_O^\top c)^\top Y[\mathrm{v}_j,a_j]$.

The two products behind the nonconvexity of the head, the bilinear score and the product of the pattern with the values, occupy, thus, two families of blocks. In the language of mechanistic interpretability~\citep{elhage2021mathematical}, the query--key blocks $Y[\mathrm{q},\mathrm{k}_j]$ lift the query--key circuit, which decides where to attend, and the weight--value blocks $Y[\mathrm{v}_j,a_j]$ lift the products of the weights with the output--value circuit, which decides what is written. With a fixed query, the query--key blocks are determined by the first moments, and every score depends on its own key only. The query, key and value of one token are not independent variables, however, since they move together as affine images of the same token.

Two groups of quantities govern the accuracy of the certificates, and both are computed from the instance alone. The first consists of \emph{certified intervals}. An interval $[\vlo_l,\vhi_l]$ is certified for a lifted scalar $w_l$ if it contains $w_l(\delta)$ for every $\delta\in\D$, and certified intervals of other affine expressions of $\xi$ are defined in the same way. Let a softmax node have certified score intervals $[\slo_j,\shi_j]$ of largest width $\Delta$. Its \emph{attention intervals} $[\alo_j,\ahi_j]$ and its \emph{normalizer interval} $[\taulo,\tauhi]$ are
\begin{equation}\label{eq:aint}
  \alo_j=\Bigl(1+\sum_{l\ne j}e^{\shi_l-\slo_j}\Bigr)^{-1},
  \enspace
  \ahi_j=\Bigl(1+\sum_{l\ne j}e^{\slo_l-\shi_j}\Bigr)^{-1},
  \enspace
  \taulo=\lse(\slo),
  \enspace
  \tauhi=\lse(\shi),
\end{equation}
and its \emph{log-attention intervals} are $[\tlo_j,\thi_j]=[\log\alo_j,\log\ahi_j]$, of widths $w_j$. The \emph{secant} of the exponential on the log-attention interval, its slope, the \emph{secant gap} and the \emph{slack budget} of the node are, respectively,
\begin{equation*}
\begin{gathered}
  \ell_j(t)=e^{\tlo_j}+m_j\,(t-\tlo_j),
  \qquad
  m_j=\frac{e^{\thi_j}-e^{\tlo_j}}{w_j},\\
  D_j=\max_{\tlo_j\le t\le\thi_j}\bigl(\ell_j(t)-e^{t}\bigr),
  \qquad
  D_{\mathrm{tot}}=1-\sum_j\alo_j,
\end{gathered}
\end{equation*}
with $\ell_j=e^{\tlo_j}$ and $D_j=0$ if $w_j=0$. These quantities are computed in closed form from the score intervals, and the next lemma shows that they are certified and gives their orders in the score widths.

\begin{lemma}[Softmax intervals]\label{lem:intervals}
Let a softmax node have certified score intervals of largest width $\Delta$, with the intervals~\eqref{eq:aint}, the secant gaps $D_j$ and the slack budget $D_{\mathrm{tot}}$. Then, the following hold.
\begin{enumerate}[label=\normalfont(\roman*), leftmargin=*]
\item The intervals $[\alo_j,\ahi_j]$, $[\taulo,\tauhi]$ and $[\tlo_j,\thi_j]$ are certified for $a_j$, $\tau$ and $t_j$, respectively.
\item The log-attention widths and the slack budget satisfy
\begin{equation*}
  w_j\le2\Delta,
  \qquad
  0\le D_{\mathrm{tot}}\le\sum_j\bigl(\ahi_j-\alo_j\bigr)\le2\Delta e^{\Delta}.
\end{equation*}
\item Every key with $w_j>0$ has the secant gap
\begin{equation}\label{eq:Dj}
  D_j=e^{\tlo_j}+m_j\bigl(\log m_j-\tlo_j-1\bigr)\le\min\Bigl\{\tfrac18w_j^{2}e^{\thi_j},\ e^{\thi_j}-e^{\tlo_j}\Bigr\}.
\end{equation}
\end{enumerate}
\end{lemma}

The proof is given in Appendix~\ref{app:proofs}. The ends of an attention interval are the weights of the key in the two extreme configurations of the scores. The log-attention widths and the slack budget are of first order in the score widths, and the secant gaps are of second order. The sandwich $e^{t_j}\le a_j\le\ell_j(t_j)$ leaves an excess of at most $D_j$ for each key, and of at most $D_{\mathrm{tot}}$ for all keys together, since $\sum_je^{t_j}\ge\sum_j\alo_j$ while the weights sum to one. These are the orders that second-order accuracy needs, since widths of first order bound the variance of a weight by a term of second order, and secant gaps of second order bound the slack of each exponential by a term of the same order.

The second group describes the nominal execution. The \emph{nominal Jacobian} $J_v$ of a node value $v$ is its derivative with respect to $\delta$ at $\delta=0$. The \emph{nominal adjoint} $\lambda^{0}_k$ of node $k$, a row vector, is the derivative with respect to $v_k$ of the specification computed from the nominal values of the nodes $0,\dots,k-1$ and a given $v_k$, as in reverse-mode differentiation~\citep{griewank2008evaluating}. The two groups meet in the \emph{value-weighted secant slack} of a softmax node, which for weights $\chi\ge0$ is the value of the fractional knapsack
\begin{equation}\label{eq:KN}
  \KN(\chi,D,D_{\mathrm{tot}})=\max\Bigl\{\sum_{j\in J_k}\chi_jd_j:\ 0\le d_j\le D_j,\ j\in J_k,\ \sum_{j\in J_k}d_j\le D_{\mathrm{tot}}\Bigr\}.
\end{equation}
The maximum is attained by filling the keys in decreasing order of $\chi_j$, each up to its secant gap $D_j$, until the slack budget $D_{\mathrm{tot}}$ is used up, and the value-weighted secant slack is at most $\sum_j\chi_jD_j$. At a node with pattern $\sigma$ and adjoint $\lambda$, the weights are $\chi_j=\pos{\lambda_j-\lambda\sigma}$, so the excess of a key is charged only to the extent that its adjoint exceeds the average adjoint under the pattern. For a single head, the adjoint of the pattern is the vector of the values. Finally, a kink whose nominal argument lies at distance $\gamma$ from its nearest breakpoint has the \emph{kink distance} $\gamma$. For certified intervals of width of order $\rho$, such as those of interval arithmetic, the log-attention widths and the slack budget are also of order $\rho$ as $\rho\to0$, the secant gaps and the value-weighted secant slack are of order $\rho^{2}$, and the Jacobians, adjoints and kink distances are of order one.

\section{Certificates through Depth}\label{sec:certificates}

A transformer is now a softmax--polynomial network, its worst case is the value of a program with quadratic and exponential relations, and a moment relaxation replaces the products of its variables by the entries of one moment matrix. Exact certification is NP-hard in general, so certificates are obtained by relaxation, and the question is how far they lie from the worst case. This section constructs the coupled relaxation, which lifts every nonlinear node of the network into one moment matrix, and proves that its gap is of second order in the radius through any number of blocks. The first moments of the relaxation are not an execution of the network, and the analysis measures, node by node, how far they are from one. These local defects are bounded for every type of node, and a telescoping identity adds them into a bound on the gap, whose constant is a sum over the nodes of a defect times an adjoint sensitivity. The section closes with intervals that are exact to first order and with kinks.

Throughout this section, the network has no selections and is defined on $\D$. It has certified intervals $[\vlo_l,\vhi_l]$ for its lifted scalars $w_l$, $l=1,\dots,L$, for the scores of its softmax nodes and for the coordinates $x_i$ of the arguments of its smooth univariate nodes and kinks, the latter denoted by $[\xlo_i,\xhi_i]$ and of width $w_i$. Every softmax node carries the attention, normalizer and log-attention intervals derived from its score intervals in closed form, or narrower certified ones, with the secants, secant gaps and slack budget computed from them. For a coordinate $i$ of a smooth univariate node or kink, the graph of its function over the interval and the band of half-height $C_{\mathcal H}w_i^{2}$ around it are
\begin{equation*}
\begin{gathered}
  \mathcal G_{k,i}=\bigl\{(x,\psi_k(x)):\ \xlo_i\le x\le\xhi_i\bigr\},\\
  \mathcal B_{k,i}=\bigl\{(x,v):\ \xlo_i\le x\le\xhi_i,\ |v-\psi_k(x)|\le C_{\mathcal H}w_i^{2}\bigr\},
\end{gathered}
\end{equation*}
and for a smooth univariate node, $\mathcal H_{k,i}\subseteq\R^{2}$ is a closed convex set that contains $\mathcal G_{k,i}$, such as its convex hull. The network is \emph{regular} if it has no kinks, every root is positive at the nominal execution, every certified interval has width at most $C\rho$, and every $\mathcal H_{k,i}$ lies in $\mathcal B_{k,i}$, with $C$ and $C_{\mathcal H}$ independent of $\rho$. With these data, every relation of the reformulation has a convex relaxation in terms of the moment matrix of the lifted vector.

\begin{definition}[Coupled relaxation]\label{def:coupled}
The \emph{coupled relaxation} $\Rc$ of the network is the conic program
\begin{alignat*}{2}
  \rc={}&\max_{\mathclap{X,\,\tau,\,t}}\quad&&\bar v_K\\*
  &\st&&\begin{aligned}[t]
    &\|\bar\delta_j\|\le\rho_j,\quad\tr Y[\delta_j,\delta_j]\le\rho_j^{2},\quad j=1,\dots,m,&&\text{for a product of balls},\\
    &|\bar\delta_i|\le\omega_i,\quad Y[\delta_i,\delta_i]\le\omega_i^{2},\quad i=1,\dots,r_0,&&\text{for a box},
  \end{aligned}\tag{C1}\label{eq:C1}\\*
  &&&\bar v_{k,i}=\bigl\langle Q_{k,i},Y[x,x]\bigr\rangle+q_{k,i}^\top\bar x+c_{k,i},\quad i=1,\dots,m_k,\ k\in\Nquad,\tag{C2}\label{eq:C2}\\*
  &&&\begin{aligned}
    &t_j=\bar s_j-\tau,\quad\tlo_j\le t_j\le\thi_j,\quad\taulo\le\tau\le\tauhi,\quad\alo_j\le\bar a_j\le\ahi_j,\\
    &(\bar a_j,1,t_j)\in\Kexp,\quad\bar a_j\le\ell_j(t_j),\quad\textstyle\sum_{l\in J_k}\bar a_l=1,\quad j\in J_k,\ k\in\Nsoft,
  \end{aligned}\tag{C3}\label{eq:C3}\\*
  &&&\begin{aligned}
    &Y[r,r]=\tfrac1d\tr\bigl(P\,Y[y,y]\,P\bigr)+\epsilon,\quad\bar r\ge\bigl(\|P\bar y\|^{2}/d+\epsilon\bigr)^{1/2},\quad k\in\Nroot,\\
    &Y[\hat z,r]=P\bar y,\quad k\in\Ndiv,
  \end{aligned}\tag{C4}\label{eq:C4}\\*
  &&&(\bar x_i,\bar v_{k,i})\in\mathcal H_{k,i},\quad i=1,\dots,m_k,\ k\in\Nuni,\tag{C5}\label{eq:C5}\\*
  &&&(\bar x_i,\bar v_{k,i})\in\conv\mathcal G_{k,i},\quad i=1,\dots,m_k,\ k\in\Nkink,\tag{C6}\label{eq:C6}\\*
  &&&\vlo_l\le\bar w_l\le\vhi_l,\quad Y[w_l,w_l]\le(\vlo_l+\vhi_l)\,\bar w_l-\vlo_l\vhi_l,\quad l=1,\dots,L,\tag{C7}\label{eq:C7}\\*
  &&&X\in\Kpsd,\quad X_{00}=1,\tag{C8}\label{eq:C8}
\end{alignat*}
in which $X$ is the moment matrix of the lifted vector $\xi=(\delta,w)$, $\tau=(\tau_k)_{k\in\Nsoft}$ and $t=(t_k)_{k\in\Nsoft}$. The index set of each family names the node to which its symbols belong.
\end{definition}

The \emph{input constraints}~\eqref{eq:C1} bound the first and second moments of the input by those of a point of the set. The \emph{quadratic constraints}~\eqref{eq:C2} and the \emph{normalization constraints}~\eqref{eq:C4} lift the relations~\eqref{eq:E1}, \eqref{eq:E3} and~\eqref{eq:E4}, together with an inequality of first moments that every execution satisfies with equality. Every quadratic node receives its own lifted variable, so the relaxation passes through depth without moments of order higher than two. The \emph{softmax constraints}~\eqref{eq:C3} relax $a_j=e^{t_j}$ by the sandwich $e^{t_j}\le\bar a_j\le\ell_j(t_j)$ and keep the normalization of the pattern exactly. The constraints~\eqref{eq:C5} and~\eqref{eq:C6} replace the graph of a univariate map by a convex set that contains it. The \emph{interval diagonals}~\eqref{eq:C7} lift the products $(w_l-\vlo_l)(\vhi_l-w_l)\ge0$, as in the envelopes of \citet{mccormick1976computability}, and bound the variance of every lifted scalar by $(\vhi_l-\bar w_l)(\bar w_l-\vlo_l)$~\citep{bhatia2000better}, which second-order accuracy requires. A quadratic specification node need not be lifted, and the objective is, then, its lifted value~\eqref{eq:liftq}. Further valid constraints, and certified intervals with interval diagonals of affine expressions of $\xi$, may be added without affecting the results of this section, and on the factors of quadratic nodes and on the arguments of roots, divisions and smooth univariate nodes they sharpen the constants. All nodes share one moment matrix, so positive semidefiniteness couples the covariances that the relaxation allows between them, whereas a relaxation that bounds one operation at a time treats each node in isolation. The first requirement on such a relaxation is validity.

\begin{proposition}[Soundness]\label{prop:sound}
The feasible set of the coupled relaxation is nonempty and compact, and $\rc\ge\pstar$.
\end{proposition}

The proof is given in Appendix~\ref{app:proofs}. Every admissible input gives a feasible point, namely the moment matrix of its execution, completed by $\tau=\lse(s)$ and $t=s-\tau\mathbf 1$ at each softmax node. Soundness holds for any certified intervals, however wide, and the accuracy of the relaxation depends on how far its feasible points are from executions. At a feasible point, the \emph{local defect} of node $k$ is
\begin{equation*}
  e_k=\bar v_k-f_k\bigl(\bar v_{\pa(k)}\bigr).
\end{equation*}
It measures how far the first moments are from an execution, and it vanishes at affine nodes. The other defects are controlled by the second moments, and the next lemmas bound them, type by type, through covariances that the interval diagonals and the input constraints keep of second order. Each bound is local, in that it involves only the moments of one node and its parents.

\begin{lemma}[Moments]\label{lem:moments}
Let $(X,\tau,t)$ be feasible for the coupled relaxation. Then, the following hold.
\begin{enumerate}[label=\normalfont(\roman*), leftmargin=*]
\item Every lifted scalar satisfies
\begin{equation*}
  0\le\Sigma[w_l,w_l]\le(\vhi_l-\bar w_l)(\bar w_l-\vlo_l)\le\tfrac14(\vhi_l-\vlo_l)^{2}.
\end{equation*}
\item The input satisfies, over a product of balls and over a box, respectively,
\begin{equation*}
  \tr\Sigma[\delta_j,\delta_j]\le\rho_j^{2}-\|\bar\delta_j\|^{2},
  \qquad
  \Sigma[\delta_i,\delta_i]\le\omega_i^{2}-\bar\delta_i^{2}.
\end{equation*}
\item Every pair of affine expressions $x$ and $y$ of $\xi$ satisfies
\begin{equation}\label{eq:nuclear}
  \nuc{\Sigma[x,y]}\le\bigl(\tr\Sigma[x,x]\ \tr\Sigma[y,y]\bigr)^{1/2}.
\end{equation}
\end{enumerate}
\end{lemma}

The proof is given in Appendix~\ref{app:proofs}. Part~(i) makes second-order accuracy possible, since a lifted scalar confined to an interval of width $w$ has a variance of at most $w^{2}/4$, whatever the rest of the moment matrix. Part~(ii) bounds the variance of the input by the room that its first moment leaves in the admissible set, and part~(iii) bounds every cross-covariance by variances, which turns these bounds into bounds on the defects of products. Quadratic nodes, which carry the scores and the products of the network, come first.

\begin{lemma}[Quadratic nodes]\label{lem:quad}
Let $(X,\tau,t)$ be feasible for the coupled relaxation, and let $e$ be the defect of a coordinate $v=x^\top Qx+q^\top x+c$ of a quadratic node. Then, the following hold.
\begin{enumerate}[label=\normalfont(\roman*), leftmargin=*]
\item The defect is
\begin{equation*}
  e=\bigl\langle Q,\Sigma[x,x]\bigr\rangle .
\end{equation*}
\item If $v$ is $x_1^\top Mx_2$ plus an affine function of $x$, with $x_1$ and $x_2$ affine in $\xi$, then
\begin{equation*}
  e=\bigl\langle M,\Sigma[x_1,x_2]\bigr\rangle,
  \qquad
  |e|\le\|M\|\bigl(\tr\Sigma[x_1,x_1]\ \tr\Sigma[x_2,x_2]\bigr)^{1/2}.
\end{equation*}
\end{enumerate}
\end{lemma}

The proof is given in Appendix~\ref{app:proofs}. The score of a key with a varying query is such a node, and its defect is the covariance of the query and key tokens weighted by the score matrix. A quadratic node is, thus, exact when its factors carry no variance, and a bilinear node already when one of its factors is fixed. The softmax is the one node whose defect does not come from a covariance, since its exponentials are relaxed by the exponential cone from below and by a secant from above.

\begin{lemma}[Softmax nodes]\label{lem:softmax}
Let $(X,\tau,t)$ be feasible for the coupled relaxation, and let a softmax node have the scores $s$, the pattern $a$, the defect $e$, the secant gaps $D_j$ and the slack budget $D_{\mathrm{tot}}$. Then, the following hold.
\begin{enumerate}[label=\normalfont(\roman*), leftmargin=*]
\item There is a vector $d$ feasible for the knapsack~\eqref{eq:KN} with
\begin{equation}\label{eq:sandwich}
  \bar a=\Bigl(1-\sum_jd_j\Bigr)\sigma(\bar s)+d .
\end{equation}
\item The defect satisfies
\begin{equation*}
  e=d-(\mathbf 1^\top d)\,\sigma(\bar s),
  \qquad
  \|e\|_1\le2\min\Bigl\{\sum_jD_j,\ D_{\mathrm{tot}}\Bigr\}.
\end{equation*}
\item Every row vector $\lambda$ satisfies
\begin{equation*}
  \lambda e=\sum_jd_j\bigl(\lambda_j-\lambda\sigma(\bar s)\bigr)\le\KN(\chi,D,D_{\mathrm{tot}}),
  \qquad
  \chi_j=\pos{\lambda_j-\lambda\sigma(\bar s)}.
\end{equation*}
\end{enumerate}
\end{lemma}

The proof is given in Appendix~\ref{app:proofs}. The relaxed weight of a key may exceed the exponential of its log-attention by up to its secant gap, and since the weights sum to one, the excess is taken back from all keys in proportion to the softmax of the relaxed scores. Along $\lambda$, which is the vector of values for a single head and an adjoint deep in a network, each excess is weighted by the amount by which $\lambda_j$ exceeds its average. The defect is of second order because the secant gaps are, whatever the variance of the scores. The output of a head, in turn, mixes the values with the weights in a quadratic node of a special form.

\begin{lemma}[Mixing nodes]\label{lem:mixing}
Let $(X,\tau,t)$ be feasible for the coupled relaxation, and let $e$ be the defect of a quadratic node $o=\sum_ja_jv_j$, where the $a_j$ are lifted attention weights and the $v_j$ are affine expressions of $\xi$. Then, the following hold.
\begin{enumerate}[label=\normalfont(\roman*), leftmargin=*]
\item The defect is
\begin{equation*}
  e=\sum_j\Sigma[v_j,a_j].
\end{equation*}
\item Every row vector $\lambda$ satisfies
\begin{equation*}
  |\lambda e|\le\sum_j\Sigma[a_j,a_j]^{1/2}\,\Sigma[\lambda v_j,\lambda v_j]^{1/2}\le\tfrac12\sum_j\bigl(\ahi_j-\alo_j\bigr)\,\Sigma[\lambda v_j,\lambda v_j]^{1/2}.
\end{equation*}
\end{enumerate}
\end{lemma}

The proof is given in Appendix~\ref{app:proofs}. For values $v_j=v^{0}_j+G_j\delta_j$ that are affine in a ball of radius $\rho_j$, the last factor is at most $\rho_j\|\lambda G_j\|$, the half-width of the range of $\lambda v_j$. The defect of a mixing node is, thus, the covariance of each weight with its value, which vanishes when the values are fixed and is of second order when both vary at first order. Normalizations come next, through a root and a division.

\begin{lemma}[Normalization]\label{lem:norm}
Let $(X,\tau,t)$ be feasible for the coupled relaxation, let $r=f(y)=(\|Py\|^{2}/d+\epsilon)^{1/2}$ be a root node with a certified interval of positive lower end $\rlo$, and let $\hat z$ be a division node of $(y,r)$. Then, the following hold.
\begin{enumerate}[label=\normalfont(\roman*), leftmargin=*]
\item The defect of the root satisfies
\begin{equation*}
  0\le e_r=\frac{\tr\bigl(P\Sigma[y,y]P\bigr)/d-\Sigma[r,r]}{\bar r+f(\bar y)}\le\frac{\tr\bigl(P\Sigma[y,y]P\bigr)}{2d\,f(\bar y)}.
\end{equation*}
\item The defect of the division satisfies
\begin{equation*}
  e_{\hat z}=-\frac{\Sigma[\hat z,r]}{\bar r},
  \qquad
  \|e_{\hat z}\|\le\frac{\bigl(\Sigma[r,r]\ \tr\Sigma[\hat z,\hat z]\bigr)^{1/2}}{\rlo}.
\end{equation*}
\end{enumerate}
\end{lemma}

The proof is given in Appendix~\ref{app:proofs}. The root is overestimated by the projected covariance of its argument, and the normalized token is displaced by its covariance with the root. Both defects are of second order when the widths are of first order, and the positive lower end of the root interval keeps the division bounded. The remaining nodes act coordinatewise.

\begin{lemma}[Univariate nodes]\label{lem:univ}
Let $(X,\tau,t)$ be feasible for the coupled relaxation, and let $e$ be the defect of a scalar smooth univariate node or kink whose argument has the certified interval $[\xlo,\xhi]$ of width $w$. Then, the following hold.
\begin{enumerate}[label=\normalfont(\roman*), leftmargin=*]
\item If the node computes $\psi$ and its set in~\eqref{eq:C5} is the convex hull of the graph of $\psi$, then
\begin{equation*}
  |e|\le\tfrac18w^{2}\sup_{\xlo\le x\le\xhi}|\psi''(x)|.
\end{equation*}
\item If the node is the rectifier, then $e=0$ when the interval does not contain $0$, and otherwise
\begin{equation*}
  0\le e\le\frac{\xhi\,(-\xlo)}{w}\le\frac w4 .
\end{equation*}
\end{enumerate}
\end{lemma}

The proof is given in Appendix~\ref{app:proofs}. By part~(i), the convex hull of the graph lies in the band $\mathcal B_{k,i}$ with $C_{\mathcal H}=\tfrac18\sup|\psi_k''|$, so it satisfies the condition of regularity. The smooth bound is of second order in the width, whereas the bound for the kink is of first order. The gated units, which compute the sigmoid linear unit and the Gaussian error linear unit through a softmax over two keys, inherit their defects from the softmax and quadratic nodes.

\begin{corollary}[Gated units]\label{cor:gated}
Let $(X,\tau,t)$ be feasible for the coupled relaxation, and let $x$ be a lifted scalar with the certified interval $[\xlo,\xhi]$. Then, the following hold.
\begin{enumerate}[label=\normalfont(\roman*), leftmargin=*]
\item If $u=\silu(x)$ is computed by the softmax node $(a_1,a_2)=\sigma(x,0)$, with secant gaps $D_j$, and by the quadratic node $u=x\,a_1$, then
\begin{equation}\label{eq:silu}
  \bigl|\bar u-\silu(\bar x)\bigr|\le|\bar x|\max\bigl\{D_1\sigma_2(\bar x,0),\ D_2\sigma_1(\bar x,0)\bigr\}+\tfrac14\bigl(\ahi_1-\alo_1\bigr)\bigl(\xhi-\xlo\bigr).
\end{equation}
\item If $u=\gelu_{\tanh}(x)$ is computed by the quadratic nodes $y_2=x^{2}$ and $y_3=c_1x+c_2xy_2$, with the constants of~\eqref{eq:sigmoids}, the softmax node $(a_1,a_2)=\sigma(y_3,0)$, with secant gaps $D_j$, and the quadratic node $u=x\,a_1$, then
\begin{equation}\label{eq:gelu}
\begin{aligned}
  \bigl|\bar u-\gelu_{\tanh}(\bar x)\bigr|\le{}&|\bar x|\max\bigl\{D_1\sigma_2(\bar y_3,0),\ D_2\sigma_1(\bar y_3,0)\bigr\}+\bigl|\Sigma[x,a_1]\bigr|\\
  &+\tfrac14c_2|\bar x|\bigl(|\bar x|\,\Sigma[x,x]+|\Sigma[x,y_2]|\bigr).
\end{aligned}
\end{equation}
\end{enumerate}
\end{corollary}

The proof is given in Appendix~\ref{app:proofs}. A gated unit, thus, has a defect of second order in the width of its argument, as a smooth univariate node does, although it is computed by a softmax and quadratic nodes. Every defect is, therefore, a product of two widths, of a width with an attention uncertainty, or a secant gap, and it is of second order when the widths are of order $\rho$, except at a kink whose interval contains its breakpoint. The question is, then, how these local defects add up through depth, since each of them is propagated by all the nodes downstream. They are added up by running the network exactly from the relaxed first moments of a prefix of its nodes. For $k=0,\dots,K$, the \emph{exact continuation} $\Gamma_k(v_0,\dots,v_k)$ is the specification computed from given values of the nodes $0,\dots,k$, with the nodes $k+1,\dots,K$ computed exactly, and its derivative in the last argument is the \emph{sensitivity} $\lambda_k=\partial_{v_k}\Gamma_k$, a row vector equal to $\lambda^{0}_k$ at the nominal execution. Thus, $\Gamma_K(v_0,\dots,v_K)=v_K$ and $\Gamma_0=\varphi$, and a continuation is defined wherever the roots that it computes are positive.

\begin{theorem}[Telescoping identity]\label{thm:telescope}
Let $(X,\tau,t)$ be feasible for the coupled relaxation, with first moments $\bar v_k$ and local defects $e_k$, and let every $\Gamma_k$ be defined at $(\bar v_0,\dots,\bar v_k)$. Then, the following hold.
\begin{enumerate}[label=\normalfont(\roman*), leftmargin=*]
\item The first moment of the specification satisfies
\begin{equation}\label{eq:telescope}
  \bar\varphi-\varphi(\bar\delta)=\sum_{k=1}^{K}\Bigl[\Gamma_k\bigl(\bar v_0,\dots,\bar v_k\bigr)-\Gamma_k\bigl(\bar v_0,\dots,\bar v_{k-1},\bar v_k-e_k\bigr)\Bigr].
\end{equation}
\item If every $\Gamma_k$ is continuously differentiable in its last argument on the segment from $\bar v_k-e_k$ to $\bar v_k$, then
\begin{equation}\label{eq:telescope2}
  \bar\varphi-\varphi(\bar\delta)=\sum_{k=1}^{K}\int_0^1\lambda_k(\theta)\,e_k\,d\theta,
  \qquad
  \lambda_k(\theta)=\partial_{v_k}\Gamma_k\bigl(\bar v_0,\dots,\bar v_{k-1},\bar v_k-(1-\theta)e_k\bigr).
\end{equation}
\end{enumerate}
\end{theorem}

The proof is given in Appendix~\ref{app:proofs}. The identity is exact. Since $\bar\delta$ is admissible, $\varphi(\bar\delta)\le\pstar$, so the gap is at most the largest right side of~\eqref{eq:telescope} over the feasible points, and each of its terms pairs the defect of one node with the sensitivity of the network downstream. The identity resembles the error analysis of a computation by adjoints, in which the error of the output is the sum of the local errors weighted by the sensitivities of the output to them, and it reduces the accuracy of the relaxation to the sizes of the defects and of the sensitivities. Bounding both gives the main result of the section.

\begin{theorem}[Second order]\label{thm:depth}
Let the network have certified intervals. Then, the following hold.
\begin{enumerate}[label=\normalfont(\roman*), leftmargin=*]
\item If, at every feasible point, every defect satisfies $\|e_k\|\le\varepsilon_k$ and every $\Gamma_k$ is Lipschitz in its last argument with constant $G_k$ on the segment of~\eqref{eq:telescope}, then
\begin{equation}\label{eq:depthbound}
  0\le\rc-\pstar\le\sum_{k=1}^{K}G_k\,\varepsilon_k .
\end{equation}
\item For a softmax node $k$, the term $G_k\varepsilon_k$ may be replaced by $\KN(\chi_k,D_k,D_{\mathrm{tot},k})$ if, for every key $j$, feasible point and $\theta\in[0,1]$,
\begin{equation*}
  \chi_{k,j}\ge\pos{\lambda_{k,j}(\theta)-\lambda_k(\theta)\sigma(\bar s)}.
\end{equation*}
\item If the network is regular, then there are $\rho_0>0$ and $K_2$ such that $\rc-\pstar\le K_2\rho^{2}$ for $\rho\le\rho_0$. Moreover, with $\varepsilon_k$ the supremum of $\|e_k\|$ over the feasible points,
\begin{equation}\label{eq:depthasym}
  \rc-\pstar\le\sup\sum_{k=1}^{K}\lambda^{0}_ke_k+O(\rho^{3})\le\sum_{k=1}^{K}\|\lambda^{0}_k\|\,\varepsilon_k+O(\rho^{3}),
\end{equation}
where the supremum is over the feasible points, and the term of a softmax node with nominal pattern $a^{0}$ is at most
\begin{equation*}
  \KN(\chi^{0}_k,D_k,D_{\mathrm{tot},k})+O(\rho^{3}),
  \qquad
  \chi^{0}_{k,j}=\pos{\lambda^{0}_{k,j}-\lambda^{0}_ka^{0}}.
\end{equation*}
\end{enumerate}
\end{theorem}

The proof is given in Appendix~\ref{app:proofs}. The theorem extends second-order accuracy from a single head to any depth. Its constant is a sum over the nodes of the defect of a node times the sensitivity of the network to it, and every sensitivity is a nominal adjoint up to a term of order $\rho$, so the constant is computed at the nominal point. Part~(i) holds at every radius and needs only Lipschitz constants of the continuations, part~(ii) refines the term of a softmax node by its value-weighted secant slack, and part~(iii) gives the order for a regular network. The order does not deteriorate with depth, because every defect enters the identity once, weighted by a sensitivity of order one, although the constant grows with the number of nodes and with the sensitivities.

Regularity asks for intervals of width of order $\rho$, and the constants of the theorem grow with these widths, so the quality of the intervals matters even when their order is right. The relaxation itself provides intervals that are exact to first order. The \emph{tightened intervals} are computed node by node in topological order from certified intervals of width of order $\rho$, such as those of interval arithmetic. At a softmax node, the intervals~\eqref{eq:aint} are first derived from the score intervals. Next, the first moment of each lifted scalar and of each score is maximized and minimized over the coupled relaxation of the network formed by this quantity and its ancestors, and the result is intersected with the current interval. Finally, each log-attention interval is replaced by the logarithm of its attention interval wherever this is narrower.

\begin{proposition}[Tightened intervals]\label{prop:tighten}
Let $\D$ be a ball of radius $\rho$, let the network be regular, and let its intervals be tightened. Then, the following hold.
\begin{enumerate}[label=\normalfont(\roman*), leftmargin=*]
\item Every tightened interval is certified.
\item The tightened interval of every lifted scalar $w_l$ has the width
\begin{equation*}
  \vhi_l-\vlo_l=2\rho\,\|\nabla w_l(0)\|+O(\rho^{2}),
\end{equation*}
which is that of the exact range of $w_l$ up to $O(\rho^{2})$.
\item The log-attention widths satisfy
\begin{equation*}
  w_j=2\rho\,\|\nabla t_j(0)\|+O(\rho^{2}),
  \qquad
  t_j=s_j-\lse(s).
\end{equation*}
\end{enumerate}
\end{proposition}

The proof is given in Appendix~\ref{app:proofs}. Since a certified interval contains the exact range, no certified interval is narrower at first order, so tightened intervals are optimal to first order. Tightening, however, needs two solves per lifted scalar. Bound propagation is cheaper, and away from kinks it is also exact to first order.

\begin{proposition}[Affine bounds]\label{prop:affine}
Let an interval method certify, for every lifted scalar $w$, affine functions $\ell_w\le w\le u_w$ of $\delta$ on $\D$ with
\begin{equation*}
  \sup_{\delta\in\D}\bigl(u_w(\delta)-\ell_w(\delta)\bigr)\le C\rho^{2},
\end{equation*}
and let it return the interval $[\min_{\D}\ell_w,\max_{\D}u_w]$. Then, the following hold.
\begin{enumerate}[label=\normalfont(\roman*), leftmargin=*]
\item The returned interval contains the range of $w$ over $\D$, and its ends lie within $C\rho^{2}$ of those of the range.
\item Linear bound propagation, forward or backward, certifies such affine bounds when, over a box of arguments of width $\omega$, the affine relaxation of every operation has a gap of at most $C'\omega^{2}$ and coefficients bounded independently of $\omega$.
\end{enumerate}
\end{proposition}

The proof is given in Appendix~\ref{app:proofs}. Chords, tangents and McCormick envelopes of smooth operations satisfy the condition of part~(ii), so CROWN~\citep{zhang2018efficient} without kinks gives intervals that are exact to first order. Interval arithmetic, by contrast, gives widths of order $\rho$ with larger constants, which enlarge the second-order constant without changing the order. Kinks are a different matter, since a piecewise affine map has no second derivative that bounds its defect.

\begin{corollary}[Kinks]\label{cor:kinks}
Let the network be regular except for rectifiers or clamps with kink distances at least $\gamma>0$, whose arguments have certified intervals of widths at most $C\rho$. Then, the following hold.
\begin{enumerate}[label=\normalfont(\roman*), leftmargin=*]
\item For $\rho<\gamma/C$, the defects of the kinks vanish, and Theorem~\ref{thm:depth}(iii) holds.
\item If the interval of an argument contains its breakpoint, the defect of the kink is bounded only by a quarter of the width of the interval, and the bound~\eqref{eq:depthbound} is of first order.
\end{enumerate}
\end{corollary}

The proof is given in Appendix~\ref{app:proofs}. Below the kink distance, a kink is affine on its interval and disappears from the analysis, and above it, a branch over the sign of the argument restores the smooth case. This dichotomy is that of stable and unstable rectifiers in the verification of networks of rectifiers, here measured by the kink distance.

\section{Second-Order Constant}\label{sec:constant}

The coupled relaxation has a gap of second order through any depth. The bound obtained so far, however, adds worst cases node by node, and it is not sharp. The worst case itself has an expansion whose second-order term is the curvature of the specification along the maximizer of its linearization, so the second-order term of a gap is also a statement about curvature. This section computes this term exactly. It first shows that, at an optimal point, the input of the relaxation concentrates at the maximizer of the linearization, so that the variance that the relaxation spends sits in the lifted nodes, each within the room that its interval leaves around its first moment. This room is measured by positional budgets, and the second-order constant is the value at the nominal point of a semidefinite program, the limit program. This is the main result of the section, and its consequences follow. The constant is the same for every interval method that is exact to first order, the network evaluated at the solution bounds the gap at any radius, tightly to second order, and one head has an explicit constant. The section closes with a heuristic for the speed of convergence to the limit.

Throughout this section, the input set is a ball, a product of balls whose gradient blocks $g_j=\nabla_j\varphi(0)$ are all nonzero, or a box whose gradient coordinates are all nonzero, each scaled by $\rho$. The gradient $g=\nabla\varphi(0)$ is nonzero, and $\rho u$ is the maximizer of $g^\top\delta$ over the input set, with $u=g/\|g\|$ for a ball, $u=(\hat\rho_jg_j/\|g_j\|)_j$ for a product of balls and $u=(\hat\omega_i\operatorname{sign}g_i)_i$ for a box. An optimal point of the relaxation, unlike the bound of Section~\ref{sec:certificates}, cannot spend the largest variance at every node at once, so locating the optimal points is the first step towards the exact constant, and it starts with the input. Variance in the input is costly, since it leaves less room for the first moment in the input set.

\begin{lemma}[Cost of variance]\label{lem:varcost}
Let $\D$ be a product of balls $\prod_j\{\|\delta_j\|\le\rho\hat\rho_j\}$, or a box whose coordinates play the role of blocks, and let $\varphi$ be twice continuously differentiable near $0$ with nonzero gradient blocks $g_j=\nabla_j\varphi(0)$. Then, there are $\rho_0>0$ and $C$ such that, for $\rho\le\rho_0$, every $\bar\delta$ and $Y[\delta,\delta]$ with
\begin{equation*}
  \begin{pmatrix}1&\bar\delta^\top\\ \bar\delta&Y[\delta,\delta]\end{pmatrix}\in\Kpsd,
  \qquad
  \tr Y[\delta_j,\delta_j]\le\rho^{2}\hat\rho_j^{2}\quad\text{for every }j,
\end{equation*}
satisfy
\begin{equation}\label{eq:varcost}
  \varphi(\bar\delta)\le\pstar-\sum_j\Bigl(\frac{\|g_j\|}{2\rho\hat\rho_j}-C\Bigr)\tr\Sigma[\delta_j,\delta_j].
\end{equation}
\end{lemma}

The proof is given in Appendix~\ref{app:proofs}. A variance of order $\rho^{2}$, thus, costs an amount of order $\rho$ in the specification, while it gains at most an amount of order $\rho^{2}$, so the optimal points of a relaxation concentrate. The lemma uses only the moments of the input and the smoothness of the specification, so it holds for every relaxation that contains the input constraints.

\begin{proposition}[Concentration]\label{prop:local}
Let the network be regular. Then, there are $\rho_0>0$ and $C$ such that, for $\rho\le\rho_0$, the following hold at every optimal point of the coupled relaxation and of every relaxation obtained from it by adding valid constraints.
\begin{enumerate}[label=\normalfont(\roman*), leftmargin=*]
\item The input satisfies
\begin{equation*}
  \tr\Sigma[\delta,\delta]\le C\rho^{3},
  \qquad
  \|\bar\delta-\rho u\|\le C\rho^{3/2}.
\end{equation*}
\item Every lifted scalar or affine expression $w$ of $\xi$ satisfies
\begin{equation*}
  \bigl|\bar w-w(0)-\rho J_wu\bigr|\le C\rho^{3/2}.
\end{equation*}
\end{enumerate}
\end{proposition}

The proof is given in Appendix~\ref{app:proofs}. To leading order, the optimal input is a point mass at the maximizer of the linearization. Concentration is what makes the constant computable, since it fixes the first moments of all nodes to first order and leaves the variances of the lifted nodes as the only freedom at second order. The relaxation may still spend variance on the lifted nodes, which only the interval diagonals control, but nodes that are affine functions of the input inherit the small variance of the input.

\begin{corollary}[Input nodes]\label{cor:inputnodes}
Let the network be regular. Then, the following hold at every optimal point of the coupled relaxation, for small $\rho$.
\begin{enumerate}[label=\normalfont(\roman*), leftmargin=*]
\item The defect of every quadratic node whose factors are affine functions of the input is at most $C\rho^{3}$.
\item The defect of a root whose argument is an affine function of the input is at most $C\rho^{3}$, and that of its division at most $C\rho^{5/2}$.
\end{enumerate}
\end{corollary}

The proof is given in Appendix~\ref{app:proofs}. Part~(ii) rests on the inequality of first moments in~\eqref{eq:C4}, which forces $\Sigma[r,r]\le\tr(P\Sigma[y,y]P)/d$, and without which the defect of the root could be negative and of second order. The score defects of a perturbed layer of normalized tokens, and the first normalization of a perturbed residual stream, thus, contribute nothing to the second-order term. In one dimension, the variance of every lifted scalar disappears as well.

\begin{corollary}[One dimension]\label{cor:onedim}
Let the input be a scalar in $[-\rho,\rho]$, let the network be regular with $\varphi'(0)\neq0$ and convex hulls for its smooth univariate nodes, and let every certified interval, those of the log-attentions included, contain the exact range of its scalar and exceed it by at most $C\rho^{2}$ at each end. Then, $\rc-\pstar=O(\rho^{3})$.
\end{corollary}

The proof is given in Appendix~\ref{app:proofs}. In one dimension, a lifted scalar with a nonzero nominal derivative is monotone near the nominal point, so its first moment sits at an end of its interval, where the interval diagonal leaves almost no variance, and a lifted scalar with a zero nominal derivative has an interval of width of order $\rho^{2}$. The log-attention intervals of~\eqref{eq:aint}, however, combine extremes of the scores that are not attained together, so they must be replaced by the logarithms of tightened attention intervals, as tightening does. A segment of inputs, such as the interpolation between two embeddings, is, then, certified to third order by the coupled relaxation alone. In higher dimensions, by contrast, the room that an interval leaves depends on the angle between the gradient of its scalar and $u$. In general, what remains free at second order is the covariance of the lifted nodes, within the room that their intervals leave around the first moments that concentration fixes, and the slacks of the exponentials. Scaling these quantities by $\rho^{2}$ and letting $\rho$ tend to zero gives a semidefinite program whose data are nominal quantities.

\begin{definition}[Limit program]\label{def:limit}
Let every certified interval have \emph{first-order ends}
\begin{equation}\label{eq:ends}
  \vhi_x=x(0)+\rho\,\hat v^{+}_x+o(\rho),
  \qquad
  \vlo_x=x(0)-\rho\,\hat v^{-}_x+o(\rho),
\end{equation}
and let the \emph{positional budget} of every scalar $x$ with a certified interval, the attention weights, normalizers and log-attentions included, be
\begin{equation}\label{eq:budget}
  b_x=\bigl(\hat v^{+}_x-J_xu\bigr)\bigl(\hat v^{-}_x+J_xu\bigr).
\end{equation}
For a symmetric matrix $\hat\Sigma$ indexed like $\xi$ and \emph{scaled slacks} $\hat d$, the \emph{scaled defects} of a quadratic coordinate $x^\top Qx+q^\top x+c$, a root $r$ of $y$, a division $\hat z$ of $(y,r)$, a softmax node with nominal pattern $a^{0}$ and a coordinate of a smooth univariate node are, respectively,
\begin{equation}\label{eq:scaleddefects}
\begin{gathered}
  \hat e=\bigl\langle Q,\hat\Sigma[x,x]\bigr\rangle,
  \qquad
  \hat e_r=\frac{\tr\bigl(P\hat\Sigma[y,y]P\bigr)/d-\hat\Sigma[r,r]}{2r^{0}},
  \qquad
  \hat e_{\hat z}=-\frac{\hat\Sigma[\hat z,r]}{r^{0}},\\
  \hat e=\hat d-\bigl(\mathbf 1^\top\hat d\bigr)a^{0},
  \qquad
  \hat e_i=\hat d_i .
\end{gathered}
\end{equation}
Let $\mathcal I$ be the set of scalars with an interval diagonal. The \emph{limit program} of the relaxation is
\begin{alignat*}{2}
  K^{\star}={}&\max_{\mathclap{\hat\Sigma,\,\hat d}}\quad&&\sum_{k}\lambda^{0}_k\hat e_k\\*
  &\st&&\hat\Sigma\in\Kpsd,\quad\hat\Sigma[\delta,\delta]=0,\tag{L1}\label{eq:A1}\\*
  &&&\hat\Sigma[x,x]\le b_x,\quad x\in\mathcal I,\tag{L2}\label{eq:A2}\\*
  &&&\hat\Sigma[r,r]\le\tfrac1d\tr\bigl(P\hat\Sigma[y,y]P\bigr),\quad k\in\Nroot,\tag{L3}\label{eq:A3}\\*
  &&&\begin{aligned}
    &0\le\hat d_j\le\tfrac12a^{0}_jb_{t_j},\quad j\in J_k,\ k\in\Nsoft,\\
    &\hat d_i\in\conv\bigl\{0,\tfrac12\psi_k''(x_i(0))\,b_{x_i}\bigr\},\quad i=1,\dots,m_k,\ k\in\Nuni,
  \end{aligned}\tag{L4}\label{eq:A4}
\end{alignat*}
where $t_j$ is the log-attention of key $j$ and $x_i$ the argument of coordinate $i$ of a smooth univariate node. The program is \emph{strictly feasible} if a feasible point satisfies strictly the inequalities of~\eqref{eq:A2}, those of~\eqref{eq:A4} with distinct bounds and those of~\eqref{eq:A3} whose argument may vary.
\end{definition}

Both factors of a budget are nonnegative, because the interval of $x$ contains $x(\rho u)=x(0)+\rho J_xu+O(\rho^{2})$. The budget is the variance, in units of $\rho^{2}$, that the interval diagonal of $x$ allows at the first moment prescribed by the concentration of optimal points. The scaled defects are the second-order parts of the local defects, the bound on the slack of a key in~\eqref{eq:A4} is the secant gap at the first moment of its log-attention, and the families~\eqref{eq:A1} and~\eqref{eq:A3} are the limits of the concentration of the input and of the inequality of first moments of the roots, respectively. The value of this program is the exact second-order constant of the relaxation.

\begin{theorem}[Second-order constant]\label{thm:limit}
Let the network be regular with certified intervals that have first-order ends and with convex hulls for its smooth univariate nodes. Let $r$ be the value of the coupled relaxation, possibly with intervals and interval diagonals of affine expressions of $\xi$, and let $K^{\star}$ be the value of its limit program. Then, the following hold.
\begin{enumerate}[label=\normalfont(\roman*), leftmargin=*]
\item The gap satisfies
\begin{equation*}
  \limsup_{\rho\to0}\frac{r-\pstar}{\rho^{2}}\le K^{\star}.
\end{equation*}
\item If every positional budget is positive, then
\begin{equation}\label{eq:limit}
  \lim_{\rho\to0}\frac{r-\pstar}{\rho^{2}}=K^{\star}.
\end{equation}
\item If, in addition, the ends~\eqref{eq:ends} hold with errors $O(\rho^{2})$ and the limit program is strictly feasible, then
\begin{equation}\label{eq:limitrate}
  r-\pstar=K^{\star}\rho^{2}+O(\rho^{3}).
\end{equation}
\end{enumerate}
\end{theorem}

The proof is given in Appendix~\ref{app:proofs}. With the expansion of the worst case to second order and $H=\nabla^{2}\varphi(0)$, the limit~\eqref{eq:limit} reads
\begin{equation*}
  r=\varphi(0)+\rho\sum_j\hat\rho_j\|g_j\|+\rho^{2}\bigl(\tfrac12u^\top Hu+K^{\star}\bigr)+o(\rho^{2}),
\end{equation*}
so the relaxation is exact to first order and overestimates the second derivative of the specification along $u$ by $2K^{\star}$. The limit program involves only nominal quantities, namely one forward pass, the nominal gradients of the lifted scalars, the nominal adjoints and the normalized ends, and it gives the second-order constant without any solve at small radii, where the accuracy of the solver limits direct measurement. The bound of Theorem~\ref{thm:depth}(iii) adds the worst case of every node separately, whereas the limit program maximizes the same sum of weighted defects jointly, under the constraints that the nodes impose on each other through one positive semidefinite covariance.

Part~(ii) requires a positive budget for every scalar with an interval diagonal. Over a ball with first-order exact intervals, however, the budget vanishes when the gradient of the scalar is parallel to $g$, as for a lifted specification, whose own interval can, then, decide the constant. Part~(ii) is, therefore, meant for a specification that is an affine function of lifted scalars without an interval of its own.

Over a box, the maximizer $\rho u$ is a vertex, and an interval method exact to first order has the ends $\hat v^{\pm}_x=\sum_i\hat\omega_i|J_{x,i}|$, so
\begin{equation*}
  b_x=\Bigl(\sum_i\hat\omega_i\bigl(|J_{x,i}|-J_{x,i}\operatorname{sign}g_i\bigr)\Bigr)\Bigl(\sum_i\hat\omega_i\bigl(|J_{x,i}|+J_{x,i}\operatorname{sign}g_i\bigr)\Bigr),
\end{equation*}
which vanishes whenever the nonzero entries of $J_x$ all have the signs of the entries of $g$, or all the opposite signs. Such scalars are common over boxes of low dimension, and the limit and the expansion are not established for them, so the experiments measure no order over a box.

The lower bound of part~(ii) is attained by a point whose input is $\rho u$ without variance and whose lifted nodes carry the covariance $\rho^{2}\hat\Sigma$ of a solution of the limit program. Several consequences follow from the form of the limit program, on the role of the intervals, on the optimal points and on a bound that is computed after the solve.

\begin{corollary}[Consequences]\label{cor:limit}
Let the hypotheses of Theorem~\ref{thm:limit}(ii) hold. Then, the following hold.
\begin{enumerate}[label=\normalfont(\roman*), leftmargin=*]
\item The constant $K^{\star}$ depends on the certified intervals only through their normalized ends, so all interval methods exact to first order give the same constant. Over a ball, they have $\hat v^{\pm}_x=\|J_x\|$, and
\begin{equation}\label{eq:budgetexact}
  b_x=\|J_x\|^{2}\sin^{2}\vartheta_x ,
\end{equation}
where $\vartheta_x$ is the angle between $J_x^\top$ and $g$.
\item The constant $K^{\star}$ is nondecreasing in every normalized end. Over a ball, exact intervals widened at each end by a fraction $\mu$ of their width have
\begin{equation*}
  b_x=\|J_x\|^{2}\bigl((1+2\mu)^{2}-\cos^{2}\vartheta_x\bigr).
\end{equation*}
\item If the hypotheses of Theorem~\ref{thm:limit}(iii) hold over a ball or a product of balls, then there is $C$ such that, for small $\rho$, every optimal point satisfies, for every input coordinate $\delta_i$ and lifted scalar $w$,
\begin{equation*}
  \tr\Sigma[\delta,\delta]\le C\rho^{4},
  \quad
  \|\bar\delta-\rho u\|\le C\rho^{2},
  \quad
  0\le\rho\,g^\top u-g^\top\bar\delta\le C\rho^{3},
  \quad
  \bigl|\Sigma[\delta_i,w]\bigr|\le C\rho^{3}.
\end{equation*}
\item Under the hypotheses of part~(iii), every optimal point satisfies
\begin{equation*}
  0\le\pstar-\varphi(\bar\delta)\le C\rho^{3},
  \qquad\text{so that}\qquad
  r-\varphi(\bar\delta)=K^{\star}\rho^{2}+O(\rho^{3}).
\end{equation*}
\end{enumerate}
\end{corollary}

The proof is given in Appendix~\ref{app:proofs}. The budget~\eqref{eq:budgetexact} vanishes when the gradient of a scalar is parallel to $g$, so that the scalar sits at an end of its range at the maximizer of the linearization, and it is largest when the gradient is orthogonal to $g$. Under the assumptions of Theorem~\ref{thm:limit}(ii), the radius $(\varepsilon/K^{\star})^{1/2}(1+o(1))$ of accuracy $\varepsilon$ is sharp.

Part~(iv) gives a bound on the gap that is computed after the solve and is valid at every radius. Every feasible point has $\bar\delta\in\D$ by~\eqref{eq:C1}, so every certificate $U$ satisfies $U-\pstar\le U-\varphi(\bar\delta)$, after projecting onto $\D$ a first moment that violates~\eqref{eq:C1} by the tolerance of the solver. At an optimal point, this bound exceeds the gap by at most $C\rho^{3}$, although $C$ is not computed. For one head, the score and mixing defects drop out of the constant.

\begin{corollary}[One-head constant]\label{cor:headconst}
Let the hypotheses of Theorem~\ref{thm:limit}(ii) hold for the coupled relaxation of the single head without a lifted output node, and let $h_j$ be the nominal value of key $j$. Then,
\begin{equation}\label{eq:headconst}
  \lim_{\rho\to0}\frac{\rc-\pstar}{\rho^{2}}=\sum_j\tfrac12a^{0}_j\,b_{t_j}\pos{h_j-\textstyle\sum_la^{0}_lh_l}.
\end{equation}
\end{corollary}

The proof is given in Appendix~\ref{app:proofs}. On the two-key head~\eqref{eq:twokey}, the nominal values are $h_1=0$ and $h_2=-1$, the log-attention of the first key has the gradient $J_{t_1}=\tfrac12\lambda e_1^\top$, the intervals are exact, and~\eqref{eq:budgetexact} gives $b_{t_1}=4\lambda^{2}/(16+\lambda^{2})$, so that~\eqref{eq:headconst} yields
\begin{equation}\label{eq:cpconst}
  K^{\star}=\frac{\lambda^{2}}{32+2\lambda^{2}} .
\end{equation}
The constant is positive whenever a key whose nominal value exceeds the average under the pattern has a positive budget, so the coupled relaxation of a head is, in general, of exact second order. It vanishes when no such key has room, as when the values of all keys are equal or no log-attention can move.

The convergence to the limit can be slow, for a geometric reason that the following heuristic describes. Over a ball, a scalar $x$ of an exact interval widened by $\mu$ has the smaller first-order room $\rho\|J_x\|(1+2\mu-|\cos\vartheta_x|)$ between the first-order position of its first moment and the ends of its interval, while the first moment is displaced from that position by a second-order term $\eta_x\rho^{2}$. When the gradient of $x$ is nearly parallel to $g$, the end blocks the first moment at moderate radii, the relaxation turns $\bar\delta$ away from $u$ at a first-order cost, and $(r-\pstar)/\rho^{2}$ stays below its limit until
\begin{equation}\label{eq:blockradius}
  \rho<\frac{\|J_x\|\bigl(1+2\mu-|\cos\vartheta_x|\bigr)}{\eta_x}.
\end{equation}
A block also requires an end within $\eta_x\rho^{2}$ of the exact end. Intervals tightened by the coupled relaxation, however, exceed the exact ends by larger second-order terms, and their ratios approach the limit from above. We expect the constant of the remainder in Theorem~\ref{thm:limit}(iii) to grow as the smallest positional budget shrinks.

\section{Implementation}\label{sec:computation}

The preceding sections establish the orders and the constants of the relaxations for exact solutions of dense programs with given certified intervals. Three practical issues stand between these results and a certificate. The moment matrix of a whole transformer has one row for every lifted scalar and is far too large for a dense semidefinite program, the intervals that feed every bound must themselves be certified, and the objective that a solver reports is not a bound, since interior-point methods stop at approximate solutions. This section addresses them in turn. It describes how the intervals are computed and shows that sparse relaxations whose blocks contain each relation keep the second order, with a constant given by a limit program, and with a chordal pattern the value of the dense relaxation. It closes with a safe dual bound that turns the inexact solution of a solver into a valid certificate.

The intervals are computed node by node in topological order, from interval arithmetic, from linear bound propagation, which is exact to first order away from kinks, or from the relaxation of the ancestors by tightening. The intervals and secant gaps of each softmax node follow from its score intervals in closed form, by~\eqref{eq:aint} and~\eqref{eq:Dj}. An end computed by a solver is a dual bound of its program that holds whatever the accuracy of the solve, and it is widened by $10^{-12}\max\{1,|v|\}$. An end of bound propagation is widened by $10^{-9}\max\{1,|v|\}$ to cover rounding. The accuracy results use only small blocks of the moment matrix, one for each relation, and keeping only these blocks preserves the soundness and the second order. This suggests replacing the positive semidefiniteness of the whole moment matrix by that of small blocks, as sparse semidefinite programming does for chordal patterns.

\begin{definition}[Clique relaxation]\label{def:clique}
Let $\mathcal C$ be a family of sets of indices of the moment matrix, each containing the constant index $0$, such that each of the constraints~\eqref{eq:C1} to~\eqref{eq:C7} involves second moments only within the blocks $X[C]$, $C\in\mathcal C$, whose entries are collected in $X_{\mathcal C}$. The \emph{clique relaxation} of the coupled relaxation is the conic program that maximizes $\bar v_K$ over $(X_{\mathcal C},\tau,t)$ subject to the constraints~\eqref{eq:C1} to~\eqref{eq:C7} and
\begin{equation}\tag{C8$'$}\label{eq:C8p}
  X[C]\in\Kpsd,\quad C\in\mathcal C,\qquad X_{00}=1.
\end{equation}
The family $\mathcal C$ satisfies the \emph{local cover condition} if each of the following groups lies in a common block, namely every lifted scalar, the factors of every quadratic node, the argument, root and division of every normalization, and each weight with its value in every mixing node.
\end{definition}

\begin{theorem}[Sparsity]\label{thm:clique}
Let $\mathcal C$ be as in Definition~\ref{def:clique}. Then, the following hold.
\begin{enumerate}[label=\normalfont(\roman*), leftmargin=*]
\item The clique relaxation is a relaxation of $\Rc$, and its value is at least $\pstar$.
\item If the graph that joins two indices sharing a block is chordal and $\mathcal C$ consists of its maximal cliques, the clique relaxation and $\Rc$ have the same value.
\item If $\mathcal C$ satisfies the local cover condition, Theorem~\ref{thm:depth} holds for the clique relaxation.
\item Under the local cover condition, Theorem~\ref{thm:limit} holds for the clique relaxation with $K^{\star}$ the value of the limit program restricted to the blocks of $\mathcal C$, which is the dense value under the assumptions of part~(ii).
\end{enumerate}
\end{theorem}

The proof is given in Appendix~\ref{app:proofs}. Part~(ii) is the completion theorem of \citet{grone1984positive}, as used in sparse semidefinite programming~\citep{fukuda2001exploiting,waki2006sums,vandenberghe2015chordal}. Parts~(iii) and~(iv), by contrast, need no chordality, since the accuracy results use only the blocks that contain a relation, so a sparse relaxation that is weaker than the dense one keeps the second order, and part~(iv) gives its constant from nominal quantities. The theorem, thus, separates two roles of sparsity, the exactness of a chordal decomposition, which preserves the value, and the locality of the analysis, which preserves the order, and the characterization of the constant by a limit program, even when the value changes.

Interior-point solvers stop at approximate solutions, and the objective they report can fall below the optimal value. A certificate must, however, hold whatever the accuracy of the solve. Every relaxation of this paper, dense or sparse, is an instance of the conic program
\begin{equation}\label{eq:generic}
  \max\bigl\{\langle F,X\rangle+f^\top x+f_0:\ \mathcal A_k(X,x)+b_k\in\mathcal K_k,\ k=1,\dots,N_{\mathrm c},\ X\in\Kpsd\bigr\},
\end{equation}
with linear maps $\mathcal A_k$, closed convex cones $\mathcal K_k$, a moment matrix or a family of blocks $X$, and the other variables collected in $x$. For multipliers $y_k$ in the dual cones $\mathcal K_k^{*}$, let
\begin{equation*}
  f_y=f+\sum_k\mathcal A_k^{x*}y_k,
  \qquad
  F_y=F+\sum_k\mathcal A_k^{X*}y_k,
  \qquad
  f_{0,y}=f_0+\sum_k y_k^\top b_k,
\end{equation*}
where $\mathcal A_k^{x*}$ and $\mathcal A_k^{X*}$ are the adjoints of the parts of $\mathcal A_k$ that act on $x$ and on $X$, respectively, so that the Lagrangian dual is
\begin{equation}\label{eq:dualprog}
  \min\bigl\{f_{0,y}:\ f_y=0,\ F_y\preceq0,\ y_k\in\mathcal K_k^{*},\ k=1,\dots,N_{\mathrm c}\bigr\}.
\end{equation}
A solver returns multipliers that satisfy $f_y=0$ and $F_y\preceq0$ only approximately, and a priori bounds on the primal variables absorb the residuals. Suppose that every feasible point of~\eqref{eq:generic} satisfies
\begin{equation*}
  x^{\mathrm{lo}}\le x\le x^{\mathrm{hi}},
  \qquad
  X_{ll}\le\beta_l\quad\text{for every index }l,
  \qquad
  \sum_{l\in G_q}\frac{X_{ll}}{\beta_l}\le1\quad\text{for every }q,
\end{equation*}
over disjoint groups $G_q$ of indices, and let $n_G$ be the number of groups plus the number of ungrouped indices with $\beta_l>0$.

\begin{proposition}[Safe dual bound]\label{prop:safe}
Let $y_k\in\mathcal K_k^{*}$, and let the a priori bounds hold. Then, the value of the program~\eqref{eq:generic} is at most
\begin{equation}\label{eq:safe}
  f_{0,y}+\sum_l\max\bigl\{(f_y)_lx^{\mathrm{lo}}_l,\ (f_y)_lx^{\mathrm{hi}}_l\bigr\}+n_G\,\lambda_{\max}\bigl(\diag(\beta)^{1/2}F_y\diag(\beta)^{1/2}\bigr)_+ .
\end{equation}
\end{proposition}

The proof is given in~\citet{ataei2026conic}. The bound is weak duality for~\eqref{eq:dualprog}, with the residuals absorbed by the a priori bounds, in the spirit of \citet{jansson2007rigorous} and \citet{neumaier2004safe}, and its last two terms vanish at a dual feasible point. For the relaxations of this paper, the intervals~\eqref{eq:C7}, the input constraints~\eqref{eq:C1} and the interval diagonals give the a priori bounds, with the blocks of the input as groups. The resulting \emph{safe value} replaces the objective of the solver everywhere, and it lets the solver stop at moderate tolerances. Evaluated in floating point, it is valid up to the rounding errors of that evaluation, chiefly those of the largest eigenvalue, which directed rounding or interval arithmetic would remove.

\section{Computational Results}\label{sec:experiments}

The theory makes predictions that can be measured, namely the order of each gap and constants computed before any solve. The coupled relaxation should be of second order through depth, with the constant of its limit program for every interval method exact to first order, and of third order over segments of inputs. Its optimal points should, moreover, concentrate at the predicted rates. This section first describes the computations and the criteria by which a measured series of gaps is read. It, then, tests the predictions on synthetic networks, where the worst case can be bracketed tightly, and on attention layers of GPT-2 small~\citep{radford2019language}, with a fixed and with a varying query. Every perturbation ranges over a ball, a disc or a product of balls.

All computations used double precision. MOSEK~\citep{mosek2026mosek,dahl2022primal} solved the relaxations, and Clarabel~\citep{goulart2024clarabel} under CVXPY~\citep{diamond2016cvxpy} checked them. Model weights were loaded through PyTorch and the Hugging Face library~\citep{paszke2019pytorch,wolf2020transformers}, and CROWN~\citep{zhang2018efficient} was run through auto\_LiRPA~\citep{xu2020automatic}, with operators for the exponential, the softmax, the log-sum-exp and the Gaussian error linear unit that use exact secants and tangents. A seeded sample of at least one unit in twenty was run again for the limit constants of the synthetic networks, the coupled relaxation of the two-key head, the constants with CROWN intervals, the gated units, the one-block networks, the concentration of the moments and the relaxations of GPT-2 with a varying query, and it reproduced every stored value.

Every reported value is the safe dual bound~\eqref{eq:safe}, valid whatever the accuracy of the solver up to rounding, and every gap brackets the worst case between an attained value and a certificate. A series of certified gaps that is consistent with an order, or faster, therefore, supports an upper bound of that order, whereas slower readings and plateaus depend on the accuracy of the solves. Each relaxation is solved in a portfolio of five settings of MOSEK, three through CVXPY with the tolerances $10^{-10}$, $10^{-9}$ and $10^{-8}$ and two through an explicit dual formulation with $10^{-10}$ and $10^{-9}$, to which the later experiments add the primal form at $10^{-10}$, and the smallest safe value is reported. A gap enters a plateau or an order only above a floor, and a series is read against its predicted order $p$ with the criteria of Table~\ref{tab:criteria}. The accuracy of the parametrization in the floor is $2\times10^{-9}\max\{1,|\pstar|\}$ in the experiments with segments, where every lifted scalar is written as its nominal value plus its linearization plus a scaled remainder coordinate, and $10^{-8}\max\{1,|\pstar|\}$ elsewhere. Bounds computed without a solver, such as those of CROWN, are widened outwards by $10^{-9}\max\{1,|v|\}$ at each end $v$. The upper-bound reading decides when it reaches smaller radii than the exact reading, since the orders are statements about small radii. These criteria were refined in the course of the experiments, and every series was read again under their final form, except that strict optimality outside the experiments with a varying query rests on the status reported by the solver.

\begin{table}[t]
\caption{Criteria by which a series of gaps is read.}
\label{tab:criteria}
\footnotesize
\begin{tabular*}{\textwidth}{@{\extracolsep\fill}l>{\raggedright\arraybackslash}p{0.70\textwidth}}
\toprule
term & criterion\\
\midrule
strictly optimal & the setting meets its tolerances, and, in the experiments with a varying query, the relative residual of its point is at most its tolerance\\
\addlinespace[3pt]
floor & the largest of (a) ten times the tolerance met by the setting that provides the value, or, when no setting is strictly optimal, ten times the larger of its requested tolerance and its reached relative gap; (b) ten times its safe slack; (c) ten times the largest inconsistency between strictly optimal solves of the same formulation, where it exceeds the safe slack by more than the tolerance; (d) ten times the spread of the safe values among the settings that met the same tolerance; (e) the accuracy of the parametrization\\
\addlinespace[3pt]
qualifying radius & a radius at which the gap lies above its floor\\
\addlinespace[3pt]
local slopes & $\log_2(\mathrm{gap}(\rho)/\mathrm{gap}(\rho/2))$ over the three smallest qualifying radii\\
\addlinespace[3pt]
settled & the ratios $(r-\pstar)/\rho^{q}$ at the three smallest qualifying radii agree within a factor of $1.3$, and the plateau is their median\\
\addlinespace[3pt]
consistent with $p$ & the ratio to $\rho^{p}$ settles, or both local slopes are at least $p-0.3$\\
\addlinespace[3pt]
faster & both local slopes are at least $p+0.6$\\
\addlinespace[3pt]
slower & both local slopes lie below $p-0.3$, without rising\\
\addlinespace[3pt]
undetermined & none of the above; with fewer than three qualifying radii, the series is not read\\
\addlinespace[3pt]
exact reading & uses only the values whose setting is strictly optimal, and can show every outcome\\
\addlinespace[3pt]
upper-bound reading & uses every value above its floor, and can show only an order or a faster one\\
\botrule
\end{tabular*}
\normalsize
\end{table}

Gaps are measured against exact worst cases where they are available, in closed form for the two-key head and by Lipschitz branch and bound with dense sampling of the boundary for inputs of low dimension. Elsewhere, they are measured against the best value of multistart projected gradient ascent, started from the maximizer of the linearization, from the projected first moments of the relaxation and from $200$ random points, or $500$ on the trained models, and polished by sequential quadratic programming, and the reported quantity is, then, a bracket. Head problems over products of balls are maximized by Newton steps with an active set. The trained models read five English sentences of $19$ to $22$ tokens, which the repository of the code lists with the positions read.

\subsection{Synthetic Networks}\label{sec:synthetic}

The synthetic networks isolate the mechanisms of the theory one at a time, on inputs of low dimension where the worst case can be computed exactly. The smallest network, N1, has width $d=3$ and Gaussian weights. Its input $\delta\in\R^{2}$ ranges over a disc of radius $\rho$ and enters as $e=e_0+B\delta$, normalized by the root mean square, with $\epsilon=10^{-5}$. One head reads the normalized token $z$ as its query and attends to it and to two fixed tokens $z_1$ and $z_2$, with the scores $(z^\top Mz,\,z^\top Mz_1,\,z^\top Mz_2)$, and a residual connection, a second normalization and a linear readout follow, so that
\begin{equation*}
\begin{gathered}
  z=\frac{e}{(\|e\|^{2}/3+\epsilon)^{1/2}},
  \qquad
  o=a_1Vz+a_2Vz_1+a_3Vz_2,\\
  \varphi=\frac{c^\top y}{(\|y\|^{2}/3+\epsilon)^{1/2}},
  \qquad
  y=e+W_Oo .
\end{gathered}
\end{equation*}
The polynomial variant N2 replaces the softmax by the quadratic mixing
\begin{equation*}
  o=(z^\top Mz)\,Vz_2+(z^\top Mz_1)\,Vz
\end{equation*}
and has no slack nodes. The twelve random networks N3 of Table~\ref{tab:n3} are pre-normalization blocks with residual connections, causal attention and a perceptron, perturbed on the residual stream of one position, with a fixed direction of the output as the specification. In seeds 2, 3, 6 and 8, depth acts along the path of the perturbed token, and in seeds 10 and 11, the keys, values and query of the second block vary through the first. The radii are $\rho_k=2^{-k}\rho_0$, $k=0,\dots,9$, from a value $\rho_0$ at which every score interval has width at most one, with $\rho_0=0.05$ for N1 and $0.1$ for N2. Finally, the reference layer has three heads, random weights, a fixed query and three keys that vary in discs, so its intervals are exact and in closed form, and its worst case is certified by spatial branch and bound.

\begin{table}[t]
\caption{Random networks N3, with width $d$, $H$ heads, $n$ positions and a perturbation of dimension $r$. GELU is the tanh form, LN layer normalization and RMS normalization by the root mean square.}
\label{tab:n3}
\footnotesize
\setlength{\tabcolsep}{3pt}
\begin{tabular*}{\textwidth}{@{\extracolsep\fill}cccccccccl}
\toprule
seed & blocks & $d$ & $H$ & $n$ & perceptron & norm. & $r$ & perturbed & read position\\
\midrule
0 & 1 & 4 & 1 & 2 & SwiGLU & RMS & 2 & 0 & earlier token, fixed query\\
1 & 1 & 4 & 2 & 3 & GELU & LN & 3 & 2 & perturbed token\\
2 & 2 & 4 & 1 & 2 & GELU & RMS & 2 & 1 & perturbed token\\
3 & 2 & 4 & 2 & 3 & SwiGLU & LN & 3 & 2 & perturbed token\\
4 & 1 & 8 & 2 & 3 & SwiGLU & RMS & 2 & 0 & earlier token, fixed query\\
5 & 1 & 8 & 1 & 2 & GELU & LN & 3 & 1 & perturbed token\\
6 & 2 & 4 & 2 & 2 & SwiGLU & RMS & 3 & 1 & perturbed token\\
7 & 1 & 4 & 1 & 3 & GELU & RMS & 2 & 0 & earlier token, fixed query\\
8 & 2 & 4 & 1 & 3 & GELU & LN & 2 & 2 & perturbed token\\
9 & 1 & 8 & 2 & 2 & SwiGLU & LN & 3 & 0 & earlier token, fixed query\\
10 & 2 & 4 & 1 & 2 & SwiGLU & RMS & 2 & 0 & earlier token\\
11 & 2 & 4 & 1 & 2 & GELU & LN & 2 & 0 & earlier token\\
\botrule
\end{tabular*}
\normalsize
\end{table}

Two relaxations are compared, the coupled relaxation $\Rc$ and the relaxation $\Rc^{+}$, which adds to the coupled relaxation the intervals and interval diagonals
\begin{equation*}\tag{C7$^{+}$}\label{eq:C7plus}
  \vlo_x\le\bar x\le\vhi_x,
  \qquad
  Y[x,x]\le(\vlo_x+\vhi_x)\,\bar x-\vlo_x\vhi_x,
  \qquad
  x\in\mathcal I^{+},
\end{equation*}
where $\mathcal I^{+}$ collects every factor of a quadratic node, every argument of a root, a division or a smooth univariate node, and the scalars $\lambda^{0}_kv_j$ of every mixing node. Certified intervals come from CROWN and from tightening. Heuristic intervals, by contrast, are estimated from dense samples and widened at each end by a fraction $\mu$ of their width, and results with them are values of relaxations, not certificates.

\begin{figure}[t]
\centering
\includegraphics[width=\textwidth]{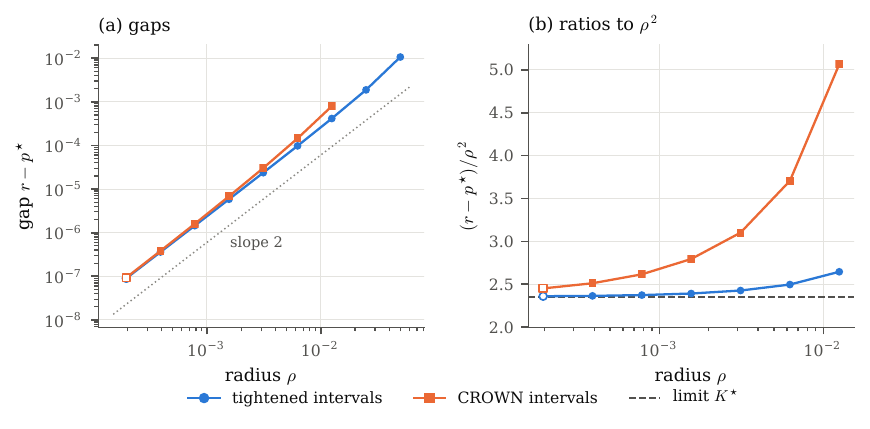}
\caption{The relaxation $\Rc^{+}$ on the network N1 with certified intervals. Panel~(a) shows the gaps with tightened and with CROWN intervals, and panel~(b) the ratios $(r-\pstar)/\rho^{2}$, with the constant $K^{\star}$ of exact intervals as a dashed line. Hollow markers lie below the floor.}
\label{fig:n1orders}
\end{figure}

On N1 with certified intervals, Figure~\ref{fig:n1orders}(a) shows the predicted second order, and Figure~\ref{fig:n1orders}(b) shows the ratios decreasing towards the constant $K^{\star}=2.353$ of exact intervals. With tightened intervals, the difference of $\Rc^{+}$ from this constant roughly halves with the radius, as~\eqref{eq:limitrate} predicts. With CROWN intervals, the ratio approaches the same constant from further above, as the invariance of Corollary~\ref{cor:limit}(i) states. At $\rho_0/128$, the ratios are $2.365$ and $2.512$, respectively.

\begin{figure}[t]
\centering
\includegraphics[width=\textwidth]{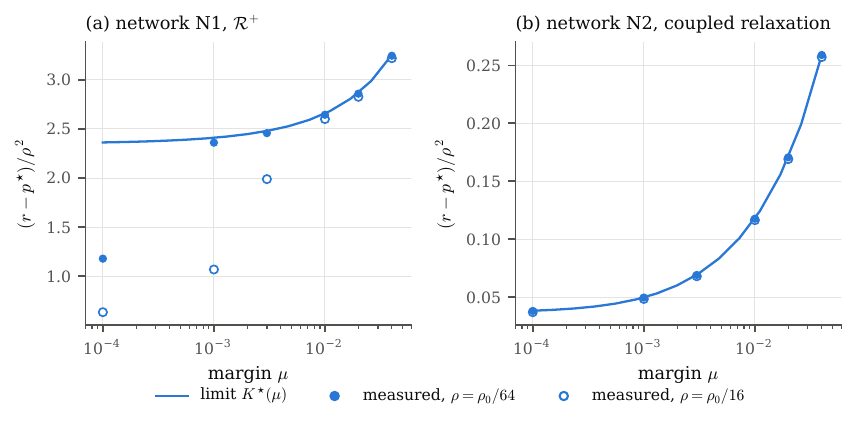}
\caption{Constants $K^{\star}(\mu)$ of the limit programs of $\Rc^{+}$ on N1 and of $\Rc$ on N2 (lines) and measured ratios at $\rho_0/64$ (filled markers) and at $\rho_0/16$ (hollow markers) against the margin of the intervals.}
\label{fig:margins}
\end{figure}

The limit program also explains why the relaxations are sensitive to their intervals. Over the margins $10^{-4}$ to $0.04$ at $\rho_0/4$, the ratio of $\Rc^{+}$ on N1 varies by a factor of $8.5$. By Corollary~\ref{cor:limit}(ii), $K^{\star}$ grows with the margin through the positional budgets, and Figure~\ref{fig:margins} shows the measured ratios following the constants $K^{\star}(\mu)$ of sampled intervals widened by $\mu$. At $\rho_0/64$ and at every margin $\mu\ge10^{-3}$, $\Rc^{+}$ agrees with its limit to within $2.1\%$, and the coupled relaxation of N2 to within $0.4\%$. At $\mu=10^{-4}$, however, the ratios lie below their limits, by $50\%$ for $\Rc^{+}$ and $0.55\%$ for N2.

At small margins and larger radii, the measured ratio lies below the limit, as the heuristic before~\eqref{eq:blockradius} describes. On N1, the gradient of one coordinate of the second normalized token makes an angle of $0.85^{\circ}$ with $-g$. With $\mu=10^{-3}$ at $\rho_0/16$, $\Rc^{+}$ places this coordinate at the end of its interval and turns $\bar\delta$ by $5.75^{\circ}$ away from $u$, and its ratio is $1.07$ against the limit $2.41$. Tightened intervals, by contrast, exceed the exact end of this coordinate by $3.2\rho^{2}$, more than the displacement $2.75\rho^{2}$ of its first moment, so they do not block, and their ratios approach the limit from above.

\begin{table}[t]
\caption{Limit constants $K^{\star}$ of $\Rc^{+}$ with exact interval ends, and settled plateaus with tightened intervals divided by them.}
\label{tab:limitall}
\footnotesize
\begin{tabular*}{\textwidth}{@{\extracolsep\fill}lcclcc}
\toprule
network & $K^{\star}$ & ratio & network & $K^{\star}$ & ratio\\
\midrule
N1 & $2.353$ & $1.009$ & seed 5 & $0.518$ & $1.010$\\
N2 & $0.037$ & $1.011$ & seed 6 & $1.579$ & $1.005$\\
seed 0 & $4.71\times10^{-3}$ & $1.105$ & seed 7 & $0.034$ & $1.009$\\
seed 1 & $0.956$ & $1.002$ & seed 8 & $1.536$ & $1.031$\\
seed 2 & $0.020$ & $1.008$ & seed 9 & $0.080$ & $1.010$\\
seed 3 & $5.04$ & $1.007$ & seed 11 & $0.098$ & $1.010$\\
seed 4 & $2.82\times10^{-3}$ & $1.026$ & reference layer & $1.219$ & $1.000$\\
\botrule
\end{tabular*}
\normalsize
\end{table}

The limit programs predict the plateaus on every network (Table~\ref{tab:limitall}). Every settled plateau of $\Rc^{+}$ on N1, N2 and the random networks lies between $0.2\%$ and $3.1\%$ above $K^{\star}$, except on seed 0, where it lies $10.5\%$ above it. No settled plateau lies below $K^{\star}$ by more than $10^{-4}K^{\star}$, so the blocking described above is not observed with tightened intervals. Seed 10, however, has too few radii above its floor. The relaxation $\Rc^{+}$ is of second order wherever it settles, and the diagonals~\eqref{eq:C7plus} lower the plateau of $\Rc$ by factors between $0.32$ and $0.97$ with CROWN intervals.

The intervals behave as Propositions~\ref{prop:tighten} and~\ref{prop:affine} predict. On all fourteen networks, the excess of the widths of CROWN intervals over the exact ranges halves with the radius, and so does that of tightened intervals, down to the accuracy of the tightening solves. At $\rho_0/16$, the median excess of an end is $1.4\%$ and $0.05\%$ of the exact width, respectively. With the unwidened ends of CROWN, the constant of the limit program agrees with that of exact ends to within $10^{-3}$ at $2^{-20}\rho_0$ on $9$ of the $10$ pairs of network and relaxation, and on all $10$ after extrapolation, as Corollary~\ref{cor:limit}(i) states. Interval arithmetic, by contrast, is not exact to first order after a normalization. With it, $\Rc^{+}$ remains, nevertheless, of second order on the eight networks tested, with constants from $19$ to $5\times10^{4}$. On segments of inputs, $\Rc^{+}$ is of third order, as Corollary~\ref{cor:onedim} predicts, with local slopes between $3.0$ and $3.4$ on N1 and seeds 1 and 2. No converged solve violates a proved bound by more than the accuracy of the solve.

On single SiLU and GELU units with eight centres and widths $2^{-k}$, $k=0,\dots,15$, the largest defect of $\Rc^{+}$ over $66$ objectives scales as $w^{2}$ on all $32$ series, as Corollary~\ref{cor:gated} predicts, and the bound~\eqref{eq:silu} is attained for SiLU, whereas the defects of the tanh form of GELU are $0.007$ to $0.94$ times~\eqref{eq:gelu}. On nine one-block networks with SwiGLU and GELU perceptrons, $\Rc^{+}$ is of second order, and its plateaus lie within $2.4\%$ of their constants, except on one network, whose plateau lies $2.8\%$ above its constant.

\begin{table}[t]
\caption{Coupled relaxation of the two-key head.}
\label{tab:twokey}
\footnotesize
\begin{tabular*}{\textwidth}{@{\extracolsep\fill}cccccc}
\toprule
$\lambda$ & $K^{\star}$ & $\rho$ & ratio & over $K^{\star}$ & extrapolated\\
\midrule
$1/4$ & $1/514$ & $3.1\times10^{-3}$ & $1.98\times10^{-3}$ & $+1.9\%$ & $+0.017\%$\\
$1/2$ & $1/130$ & $1.6\times10^{-3}$ & $7.77\times10^{-3}$ & $+0.96\%$ & $+0.062\%$\\
$1$ & $1/34$ & $7.8\times10^{-4}$ & $0.030$ & $+0.43\%$ & $+4\times10^{-4}\%$\\
$2$ & $1/10$ & $3.9\times10^{-4}$ & $0.100$ & $+0.17\%$ & $+0.003\%$\\
\botrule
\end{tabular*}
\normalsize
\end{table}

On the two-key head, Table~\ref{tab:twokey} gives, for four values of $\lambda$, the ratio $(r-\pstar)/\rho^{2}$ of the coupled relaxation at the smallest resolved radius, its excess over~\eqref{eq:cpconst} and its linear extrapolation. The ratio approaches~\eqref{eq:cpconst} monotonically from above, with an excess that halves with the radius, as~\eqref{eq:limitrate} predicts. On the reference layer, the constant $K^{\star}=1.219$ of $\Rc^{+}$, computed from nominal quantities before any solve, agrees with $(r-\pstar)/\rho^{2}$ at $\rho=3.9\times10^{-4}$ to a relative $2.3\times10^{-5}$.

The optimal moments concentrate at the rates $\rho^{4}$, $\rho^{2}$ and $\rho^{3}$ of Corollary~\ref{cor:limit}(iii) for the input variance, the distance $\|\bar\delta-\rho u\|$ and the largest covariance of the input with a lifted scalar, faster than the rates $\rho^{3}$, $\rho^{3/2}$ and $\rho^{5/2}$ that Proposition~\ref{prop:local} and Lemma~\ref{lem:moments}(iii) guarantee. On the two-key head with $\lambda=\tfrac12$ and on the reference layer, all three settle at these rates, with $\tr\Sigma[\delta,\delta]/\rho^{4}$ between $0.057$ and $0.061$ on the former. On seed 1, the distance and the covariance follow them, and on N1 and N2, the distance is consistent with $\rho^{2}$, while the variance and the covariance reach the accuracy of the solver at moderate radii. No series is slower than these rates.

\subsection{Attention Layers of GPT-2}\label{sec:gpt2results}

The trained model tests the theory on real attention layers, whose patterns and values are not designed for it, first with a fixed query and then with a varying one. With a fixed query, the scores of a head are affine in the keys. The experiment takes the twelve heads of layers $0$, $5$ and $11$ of GPT-2 small at query positions $4$ and $8$ of five prompts, $60$ instances in all, with the normalized tokens of the keys in balls of relative radius $\rho_{\mathrm{rel}}=8\times10^{-3}\cdot2^{-k}$, in units of the norm of each token. Each key is reduced to the span of the gradients of its scores and values in the twelve heads, of dimension $24$, since the specification depends on the key only through this span. The specifications read the output of the layer along a random unit direction, (a), or along the difference of the unembeddings of the two leading next tokens, (b). The joint relaxation $\Rc^{+}$ of the layer is solved in clique form with one block for each key, which holds the constant, the coordinates of the key and its weights in the twelve heads, together with the products of these weights with the constraint of the ball as valid constraints. The worst case is bracketed by local ascent from $501$ starts, and the constants were computed before any radius was measured.

\begin{table}[t]
\caption{Joint relaxation of GPT-2 attention layers with a fixed query, with the median of $K^{\star}$ over the ten instances of a layer and specification and the range of the relative error of $(r-\pstar)/\rho^{2}$ against $K^{\star}$ at the smallest qualifying radius.}
\label{tab:gpt2}
\footnotesize
\begin{tabular*}{\textwidth}{@{\extracolsep\fill}llcc}
\toprule
layer & specification & $K^{\star}$ & relative error at the smallest radius\\
\midrule
0 & (a) & $306$ & $0.05$--$0.23\%$\\
0 & (b) & $590$ & $0.06$--$0.21\%$\\
5 & (a) & $761$ & $0.10$--$0.31\%$\\
5 & (b) & $2288$ & $0.08$--$0.25\%$\\
11 & (a) & $2058$ & $0.08$--$0.23\%$\\
11 & (b) & $11415$ & $0.09$--$0.30\%$\\
\botrule
\end{tabular*}
\normalsize
\end{table}

The joint relaxation is of second order on all $60$ instances, within $0.05\%$ to $0.31\%$ of $K^{\star}$ at the smallest radius (Table~\ref{tab:gpt2}), and its linear extrapolations lie within $0.26\%$ of it. This agreement, however, holds at small radii only. At $\rho_{\mathrm{rel}}=8\times10^{-3}$, the gap is a median of $1.35$ times $K^{\star}\rho^{2}$, and it lies within $10\%$ of $K^{\star}\rho^{2}$ on every instance only for $\rho_{\mathrm{rel}}\le10^{-3}$.

When the query varies, by contrast, its self-score is quadratic in the input. The experiment perturbs the normalized token read at position $4$ or $8$ within a disc,
\begin{equation*}
  z_i=\bar z_i+\rho_{\mathrm{rel}}\|\bar z_i\|B\xi,
  \qquad
  \|\xi\|\le1,
\end{equation*}
where the columns of $B$ are the two leading right singular vectors of the Jacobian of the output of the layer or two random directions, and the specification reads the output along a random unit direction. The worst case is bracketed by branch and bound over the disc. The $24$ instances are layers $0$, $5$ and $11$, positions $4$ and $8$, two prompts and both choices of $B$, at $\rho_{\mathrm{rel}}=8\times10^{-3}\cdot2^{-k}$, $k=0,\dots,10$, continued to $k=14$ where the gaps still exceed their floors. The relaxation $\Rc^{+}$ is dense, with moment matrices of side $63$ at position $4$ and $111$ at position $8$, and uses CROWN intervals.

Every series of $\Rc^{+}$ is consistent with second order, on all $24$ instances, and its settled plateaus of $(r-\pstar)/\rho^{2}$ lie between $1.002$ and $1.012$ times the constant $K^{\star}$ of its limit program, with a median of $1.005$.

\section{Conclusion}\label{sec:conclusion}

This paper has developed an accuracy theory for conic certificates of transformers of any depth. Written as a network of softmax, quadratic and normalization relations, a transformer is certified by one moment relaxation with a gap of second order through any depth, whose constant is a sum of local defects weighted by adjoint sensitivities. The exact second-order constant of each relaxation is the value of a semidefinite program at the nominal point, the same for every interval method that is exact to first order, and sparse relaxations keep the second order. At a fixed radius, the network evaluated at the solution bounds the gap from above, tightly to second order where the constant is attained. On synthetic networks and on attention layers of GPT-2 small, the measured orders are those predicted and the plateaus lie close above the computed constants. The certificates, thus, come with the order and the leading constant of their distance from the worst case, computed before any solve, and with a bound on that distance computed after it, which the verifiers that propagate bounds through each operation do not provide.

Three directions for future work stand out. The first goes beyond second order. Where the limit program has a positive value, the coupled relaxation is of exact second order, and higher orders need constraints that it lacks, such as valid cuts along the gradient of the specification or constraints that tie each node to its expansion in the input. Kinks at the nominal point and unstable routing, by contrast, reduce every bound to first order, and the positional budgets vanish more often over boxes than over balls, so these cases call for a different analysis. The second concerns scale. Measuring and exploiting the orders requires solves whose accuracy matches the gaps, and interior-point solvers lose this accuracy as the moment matrix grows. Hence, solvers that exploit the cliques and return safe dual bounds are needed, and multipliers assembled from the first-order problem and from the limit program might even give a certificate that is exact to second order without any solve at the radius. The third turns the analysis into design. The second-order constant is the value of a semidefinite program whose data are smooth in the weights, computed without any solve at a positive radius. We expect that training can penalize it to make a model certifiable at a chosen radius at a moderate cost in accuracy, but this has not been tested.

\backmatter

\section*{Declarations}

\bmhead{Funding}
This work received no funding.

\bmhead{Competing interests}
The author declares no competing interests.

\bmhead{Data and code availability}
The code and data are available in the repository \mbox{\url{https://github.com/chimera1001/conic-transformer-cert/tree/main/depth}}.

\begin{appendices}
\renewcommand{\theequation}{\thesection\arabic{equation}}
\makeatletter\@addtoreset{equation}{section}\makeatother
\renewcommand{\theHequation}{app.\thesection.\arabic{equation}}
\renewcommand{\theHtable}{app.\thesection.\arabic{table}}
\renewcommand{\theHfigure}{app.\thesection.\arabic{figure}}
\section{Proofs}\label{app:proofs}

The proofs follow the order of the body. Constants written $C$, $C'$ and $C''$ depend only on the network and the certified intervals per unit radius, never on the feasible point, and they may change from line to line. For a feasible point, $\nu=\tr\Sigma[\delta,\delta]$ denotes the total variance of the input.

\begin{proof}[Proof of Proposition~\ref{prop:components}]
The four parts are proved in order.
\begin{enumerate}[label=\normalfont(\roman*), leftmargin=*]
\item For head $h$ and query position $i$, the score of key $j$ is
\begin{equation*}
  s_j=\gamma(W_Qz_i+b_Q)^\top R_i^\top R_j(W_Kz_j+b_K),
\end{equation*}
with the rotations $R_i$ and $R_j$ of rotary embeddings and the scale $\gamma$, which is $z_i^\top M_jz_j$ with $M_j=\gamma W_Q^\top R_i^\top R_jW_K$ plus an affine function of $(z_i,z_j)$. A sink adds a constant score, a window restricts the keys, grouped heads share their key and value nodes, and the output $\sum_ja_jv_j$ with $v_j=W_Vz_j+b_V$ is quadratic in $(a,z)$. Once the selection of a router is fixed, the gates are a softmax over the selected logits, and the output $\sum_eg_eE_e$ is quadratic in the gates and the outputs of the experts, which are perceptrons.
\item Layer normalization with gain $g_{\mathrm N}$ and bias $b_{\mathrm N}$ is
\begin{equation*}
  g_{\mathrm N}\odot\frac{Py}{(\|Py\|^{2}/d+\epsilon)^{1/2}}+b_{\mathrm N}=g_{\mathrm N}\odot\hat z+b_{\mathrm N},
\end{equation*}
with the root $r=(\|Py\|^{2}/d+\epsilon)^{1/2}$ and the division $\hat z=Py/r$. Normalization by the root mean square is the case $P=I$ and $b_{\mathrm N}=0$, and the normalization of queries and keys applies the same construction to them.
\item Since $\sigma_1(x,0)=e^{x}/(e^{x}+1)$,
\begin{equation*}
  2\sigma_1(2x,0)-1=\frac{e^{2x}-1}{e^{2x}+1}=\tanh(x),
\end{equation*}
and $\gelu_{\tanh}(x)=\tfrac12x(1+\tanh(y))$ with $2y=\kappa(x)$, the argument of the tanh form, and $\tfrac12(1+\tanh y)=\sigma_1(2y,0)$. This proves the identities~\eqref{eq:sigmoids}. The argument $\kappa(x)$ is computed by the quadratic nodes $y_2=x^{2}$ and $y_3=c_1x+c_2xy_2$, the gate by the softmax node over $(y_3,0)$ and the unit by the quadratic node $x\,a_1$. The Hadamard product of the gate and the linear branch of a gated perceptron is quadratic in the outputs of the two branches.
\item Residual connections and the unembedding are affine, and $\log\sigma_a(\ell)=\ell_a-\lse(\ell)$ is the log-attention $t_a$ of a softmax node over the logits $\ell$.\qedhere
\end{enumerate}
\end{proof}

\begin{proof}[Proof of Lemma~\ref{lem:reform}]
Let $(v,\tau,t)$ be feasible. We show by induction over the topological order that $v_k=f_k(v_{\pa(k)})$ for every node $k\ge1$. For affine and quadratic nodes, this is~\eqref{eq:E1}. For a softmax node, the constraints~\eqref{eq:E2} give $a_j=e^{s_j-\tau}$ and $\sum_ja_j=1$, so $\tau=\lse(s)$ and $a=\sigma(s)$. For a root node, \eqref{eq:E3} gives the positive square root $r=(\|Py\|^{2}/d+\epsilon)^{1/2}$, and for a division node, \eqref{eq:E4} with $r>0$ gives $\hat z=Py/r$. Since $v_0\in\D$, the tuple $v$ is the execution from $v_0$, completed by $\tau=\lse(s)$ and $t=s-\tau\mathbf 1$. Conversely, such a completed execution from an admissible input satisfies~\eqref{eq:E1} to~\eqref{eq:E4}, because every root is positive on $\D$. The feasible points are, therefore, the completed executions, and the objective is the same coordinate $v_K$ as in the certification problem, so the value is $\pstar$.
\end{proof}

\begin{proof}[Proof of Lemma~\ref{lem:intervals}]
The three parts are proved in order.
\begin{enumerate}[label=\normalfont(\roman*), leftmargin=*]
\item Fix $\delta\in\D$ and write $s=s(\delta)$, so that $\slo_l\le s_l\le\shi_l$ for every key $l$. The weight $a_j=\bigl(1+\sum_{l\ne j}e^{s_l-s_j}\bigr)^{-1}$ is nonincreasing in every $s_l$ with $l\ne j$ and nondecreasing in $s_j$, so
\begin{equation*}
  \alo_j=\Bigl(1+\sum_{l\ne j}e^{\shi_l-\slo_j}\Bigr)^{-1}\le a_j\le\Bigl(1+\sum_{l\ne j}e^{\slo_l-\shi_j}\Bigr)^{-1}=\ahi_j .
\end{equation*}
The function $\lse$ is nondecreasing in every coordinate, which gives $\taulo\le\tau\le\tauhi$, and $t_j=\log a_j$ with the logarithm increasing gives $\tlo_j\le t_j\le\thi_j$.
\item For $l\ne j$, the score widths are at most $\Delta$, so
\begin{equation*}
  \shi_l-\slo_j=(\slo_l-\shi_j)+(\shi_l-\slo_l)+(\shi_j-\slo_j)\le(\slo_l-\shi_j)+2\Delta .
\end{equation*}
Hence,
\begin{equation*}
  1+\sum_{l\ne j}e^{\shi_l-\slo_j}\le e^{2\Delta}\bigl(1+\sum_{l\ne j}e^{\slo_l-\shi_j}\bigr),
\end{equation*}
that is, $\ahi_j\le e^{2\Delta}\alo_j$, which is $w_j\le2\Delta$. For the budget, take any $\delta\in\D$. By part~(i) and since the weights sum to one,
\begin{equation*}
  D_{\mathrm{tot}}=\sum_j\bigl(a_j(\delta)-\alo_j\bigr)\in\Bigl[0,\ \sum_j\bigl(\ahi_j-\alo_j\bigr)\Bigr].
\end{equation*}
Moreover,
\begin{equation*}
  \ahi_j-\alo_j=\ahi_j(1-e^{-w_j})\le\ahi_jw_j\le2\Delta\,\ahi_j,
\end{equation*}
and
\begin{equation*}
  \ahi_j=\frac{e^{\shi_j}}{e^{\shi_j}+\sum_{l\ne j}e^{\slo_l}}\le\frac{e^{\shi_j}}{\sum_le^{\slo_l}}\le e^{\Delta}\,\frac{e^{\slo_j}}{\sum_le^{\slo_l}},
\end{equation*}
so $\sum_j\ahi_j\le e^{\Delta}$ and $\sum_j(\ahi_j-\alo_j)\le2\Delta e^{\Delta}$.
\item Let $w=w_j>0$ and $g(t)=\ell_j(t)-e^{t}$ on $[\tlo_j,\thi_j]$. The function $g$ is strictly concave, vanishes at both ends and has the derivative $g'(t)=m_j-e^{t}$. By the strict convexity of the exponential, $e^{\tlo_j}<m_j<e^{\thi_j}$, so $g$ attains its maximum at the interior point $t^\star=\log m_j$, where
\begin{equation*}
  D_j=g(t^\star)=e^{\tlo_j}+m_j(\log m_j-\tlo_j)-m_j,
\end{equation*}
which is the closed form~\eqref{eq:Dj}. For the first bound, the function $g(t)-\tfrac12e^{\thi_j}(t-\tlo_j)(\thi_j-t)$ has the second derivative $e^{\thi_j}-e^{t}\ge0$ and vanishes at both ends, so it is convex and nonpositive. Hence,
\begin{equation*}
  g(t)\le\tfrac12e^{\thi_j}(t-\tlo_j)(\thi_j-t)\le\tfrac18w^{2}e^{\thi_j}.
\end{equation*}
For the second bound, $\ell_j(t)\le e^{\thi_j}$ and $e^{t}\ge e^{\tlo_j}$ on the interval.\qedhere
\end{enumerate}
\end{proof}

\begin{proof}[Proof of Proposition~\ref{prop:sound}]
Let $\delta\in\D$, let $v_k=v_k(\delta)$ be its execution, let $\xi=(\delta,w)$ be its lifted vector and let $X=(1,\xi^\top)^\top(1,\xi^\top)$. Complete it by $\tau=\lse(s)$ and $t=s-\tau\mathbf 1$ at every softmax node. Then, $\bar\xi=\xi$, $Y=\xi\xi^\top$ and $\Sigma=0$, so every lifted product is the product of the values, and the constraints hold as follows. The input constraints~\eqref{eq:C1} hold since $\|\delta_j\|\le\rho_j$ and $\tr Y[\delta_j,\delta_j]=\|\delta_j\|^{2}$, and likewise for a box. The quadratic constraints~\eqref{eq:C2} hold since the lifted value~\eqref{eq:liftq} equals $q(x)$ when $Y[x,x]=xx^\top$. For~\eqref{eq:C3}, $a_j=e^{t_j}$ gives $(a_j,1,t_j)\in\Kexp$, the secant lies above the exponential on $[\tlo_j,\thi_j]$, which contains $t_j$, and the intervals are certified. For~\eqref{eq:C4}, $Y[r,r]=r^{2}=\|Py\|^{2}/d+\epsilon$, the inequality of first moments holds with equality, and $Y[\hat z,r]=\hat zr=Py$. For~\eqref{eq:C5} and~\eqref{eq:C6}, the point $(x_i,v_{k,i})$ lies on the graph $\mathcal G_{k,i}$, since the interval of $x_i$ is certified. For~\eqref{eq:C7}, the inequality $(w_l-\vlo_l)(\vhi_l-w_l)\ge0$ is $w_l^{2}\le(\vlo_l+\vhi_l)w_l-\vlo_l\vhi_l$. Finally, $X\in\Kpsd$ and $X_{00}=1$. The objective equals $\varphi(\delta)$, so the feasible set is nonempty and $\rc\ge\varphi(\delta)$ for every $\delta\in\D$, whence $\rc\ge\pstar$.

The feasible set is closed, because $\Kexp$ and the sets $\mathcal H_{k,i}$ are closed, the convex hull of the compact graph $\mathcal G_{k,i}$ is compact, and the other constraints are continuous equations and inequalities. The variables $\tau$ and $t$ lie in their intervals. The diagonal entries of $Y$ are bounded, those of the input by~\eqref{eq:C1} and those of the lifted scalars by~\eqref{eq:C7}, which gives $Y[w_l,w_l]\le\max\{(\vlo_l)^{2},(\vhi_l)^{2}\}$ since $\bar w_l\in[\vlo_l,\vhi_l]$. A positive semidefinite matrix with bounded diagonal is bounded, since $|X_{pq}|\le(X_{pp}X_{qq})^{1/2}$. Hence, the feasible set is compact.
\end{proof}

\begin{proof}[Proof of Lemma~\ref{lem:moments}]
The three parts are proved in order.
\begin{enumerate}[label=\normalfont(\roman*), leftmargin=*]
\item By~\eqref{eq:C8}, $\Sigma\in\Kpsd$, so its diagonal entry $\Sigma[w_l,w_l]$ is nonnegative. The interval diagonal~\eqref{eq:C7} gives
\begin{equation*}
  \Sigma[w_l,w_l]=Y[w_l,w_l]-\bar w_l^{2}\le(\vlo_l+\vhi_l)\bar w_l-\vlo_l\vhi_l-\bar w_l^{2}=(\vhi_l-\bar w_l)(\bar w_l-\vlo_l),
\end{equation*}
and the inequality of the arithmetic and geometric means bounds the last product by $\tfrac14(\vhi_l-\vlo_l)^{2}$.
\item The input constraints~\eqref{eq:C1} give
\begin{equation*}
  \tr\Sigma[\delta_j,\delta_j]=\tr Y[\delta_j,\delta_j]-\|\bar\delta_j\|^{2}\le\rho_j^{2}-\|\bar\delta_j\|^{2},
\end{equation*}
and the box case is the same coordinate by coordinate.
\item The matrix $\bigl(\begin{smallmatrix}A&C\\ C^\top&B\end{smallmatrix}\bigr)$ with $A=\Sigma[x,x]$, $B=\Sigma[y,y]$ and $C=\Sigma[x,y]$ is the covariance of the stacked expression $(x,y)$, so it is positive semidefinite. For a matrix $W$ with $\|W\|\le1$ and $\theta>0$, the matrix $\bigl(\begin{smallmatrix}\theta I&-W\\ -W^\top&I/\theta\end{smallmatrix}\bigr)$ is positive semidefinite, because its Schur complement $(I-W^\top W)/\theta$ is. The inner product of two positive semidefinite matrices is nonnegative, so
\begin{equation*}
  \theta\tr A-2\langle C,W\rangle+\tr B/\theta\ge0 .
\end{equation*}
Minimizing over $\theta$ gives $\langle C,W\rangle\le(\tr A\,\tr B)^{1/2}$, and the maximum of $\langle C,W\rangle$ over $\|W\|\le1$ is $\nuc{C}$, which proves the bound~\eqref{eq:nuclear}. If $\tr A=0$, then $A=0$ and $C=0$.\qedhere
\end{enumerate}
\end{proof}

\begin{proof}[Proof of Lemma~\ref{lem:quad}]
The two parts are proved in order.
\begin{enumerate}[label=\normalfont(\roman*), leftmargin=*]
\item By the constraint~\eqref{eq:C2} and the lifted value~\eqref{eq:liftq}, $\bar v=q(\bar x)+\langle Q,\Sigma[x,x]\rangle$, while $f(\bar x)=q(\bar x)$.
\item The lifted value of $x_1^\top Mx_2$ is
\begin{equation*}
  \langle M,Y[x_1,x_2]\rangle=\bar x_1^\top M\bar x_2+\langle M,\Sigma[x_1,x_2]\rangle,
\end{equation*}
and the affine part has no defect, so $e=\langle M,\Sigma[x_1,x_2]\rangle$. The trace duality $|\langle M,C\rangle|\le\|M\|\,\nuc{C}$ and the bound~\eqref{eq:nuclear} give the bound on $|e|$.\qedhere
\end{enumerate}
\end{proof}

\begin{proof}[Proof of Lemma~\ref{lem:softmax}]
The three parts are proved in order.
\begin{enumerate}[label=\normalfont(\roman*), leftmargin=*]
\item Let $d_j=\bar a_j-e^{t_j}$. The exponential cone $(\bar a_j,1,t_j)\in\Kexp$ states $\bar a_j\ge e^{t_j}$, so $d_j\ge0$, and the secant gives $d_j\le\ell_j(t_j)-e^{t_j}\le D_j$, because $t_j\in[\tlo_j,\thi_j]$. Summing, $\sum_je^{t_j}=1-\sum_jd_j$. Since $t_j=\bar s_j-\tau$, the ratios $e^{t_j}/\sum_le^{t_l}$ equal $\sigma_j(\bar s)$, so $e^{t_j}=(1-\sum_ld_l)\,\sigma_j(\bar s)$, which is the sandwich form~\eqref{eq:sandwich}. Moreover,
\begin{equation*}
  \sum_jd_j=1-\sum_je^{t_j}\le1-\sum_je^{\tlo_j}=D_{\mathrm{tot}},
\end{equation*}
so $d$ satisfies the bounds and the budget of the knapsack~\eqref{eq:KN}.
\item By part~(i),
\begin{equation*}
  e=\bar a-\sigma(\bar s)=d-(\mathbf 1^\top d)\sigma(\bar s),
\end{equation*}
and
\begin{equation*}
  \|e\|_1\le\|d\|_1+(\mathbf 1^\top d)\|\sigma(\bar s)\|_1=2\,\mathbf 1^\top d,
\end{equation*}
which is at most $2\sum_jD_j$ by the bounds and at most $2D_{\mathrm{tot}}$ by the budget of the knapsack.
\item For a row vector $\lambda$,
\begin{equation*}
  \lambda e=\sum_jd_j\lambda_j-\Bigl(\sum_jd_j\Bigr)\lambda\sigma(\bar s)=\sum_jd_j\bigl(\lambda_j-\lambda\sigma(\bar s)\bigr)\le\sum_jd_j\chi_j ,
\end{equation*}
since $d\ge0$, and the right side is at most $\KN(\chi,D,D_{\mathrm{tot}})$ because $d$ is feasible for the knapsack.\qedhere
\end{enumerate}
\end{proof}

\begin{proof}[Proof of Lemma~\ref{lem:mixing}]
The two parts are proved in order.
\begin{enumerate}[label=\normalfont(\roman*), leftmargin=*]
\item The lifted value of the node is
\begin{equation*}
  \bar o=\sum_jY[v_j,a_j]=\sum_j\bigl(\bar v_j\bar a_j+\Sigma[v_j,a_j]\bigr),
\end{equation*}
while $f(\bar a,\bar v)=\sum_j\bar a_j\bar v_j$.
\item By part~(i), $\lambda e=\sum_j\Sigma[\lambda v_j,a_j]$. Lemma~\ref{lem:moments}(iii) for scalars bounds each term by $\Sigma[a_j,a_j]^{1/2}\Sigma[\lambda v_j,\lambda v_j]^{1/2}$, and Lemma~\ref{lem:moments}(i) with the certified interval $[\alo_j,\ahi_j]$ gives $\Sigma[a_j,a_j]^{1/2}\le\tfrac12(\ahi_j-\alo_j)$.\qedhere
\end{enumerate}
\end{proof}

\begin{proof}[Proof of Lemma~\ref{lem:norm}]
The two parts are proved in order.
\begin{enumerate}[label=\normalfont(\roman*), leftmargin=*]
\item By~\eqref{eq:C4}, $Y[r,r]=\tfrac1d\tr(PY[y,y]P)+\epsilon$. With $Y[r,r]=\bar r^{2}+\Sigma[r,r]$ and $Y[y,y]=\bar y\bar y^\top+\Sigma[y,y]$,
\begin{equation*}
  \bar r^{2}+\Sigma[r,r]=\frac{\|P\bar y\|^{2}+\tr(P\Sigma[y,y]P)}{d}+\epsilon=f(\bar y)^{2}+\frac{\tr(P\Sigma[y,y]P)}{d}.
\end{equation*}
The inequality of first moments in~\eqref{eq:C4} is $\bar r\ge f(\bar y)$, so $e_r=\bar r-f(\bar y)\ge0$ and
\begin{equation*}
  e_r=\frac{\bar r^{2}-f(\bar y)^{2}}{\bar r+f(\bar y)}=\frac{\tr(P\Sigma[y,y]P)/d-\Sigma[r,r]}{\bar r+f(\bar y)}\le\frac{\tr(P\Sigma[y,y]P)}{2d\,f(\bar y)},
\end{equation*}
since $\Sigma[r,r]\ge0$ and $\bar r+f(\bar y)\ge2f(\bar y)$.
\item By~\eqref{eq:C4},
\begin{equation*}
  Y[\hat z,r]=\bar r\,\bar{\hat z}+\Sigma[\hat z,r]=P\bar y,
\end{equation*}
so $\bar{\hat z}=(P\bar y-\Sigma[\hat z,r])/\bar r$ and
\begin{equation*}
  e_{\hat z}=\bar{\hat z}-P\bar y/\bar r=-\Sigma[\hat z,r]/\bar r.
\end{equation*}
The bound~\eqref{eq:nuclear} applied to the column $\Sigma[\hat z,r]$ gives
\begin{equation*}
  \|\Sigma[\hat z,r]\|\le(\Sigma[r,r]\,\tr\Sigma[\hat z,\hat z])^{1/2},
\end{equation*}
and $\bar r\ge\rlo$ by~\eqref{eq:C7}.\qedhere
\end{enumerate}
\end{proof}

\begin{proof}[Proof of Lemma~\ref{lem:univ}]
The two parts are proved in order.
\begin{enumerate}[label=\normalfont(\roman*), leftmargin=*]
\item By the theorem of Carath\'eodory, a point of the convex hull of the graph is a finite convex combination $(\bar x,\bar v)=\sum_i\mu_i(x_i,\psi(x_i))$ with $x_i\in[\xlo,\xhi]$. With $C_\psi=\sup|\psi''|$ over the interval and $V=\sum_i\mu_i(x_i-\bar x)^{2}$, Taylor's theorem gives
\begin{equation*}
  \bar v-\psi(\bar x)=\sum_i\mu_i\bigl(\psi(x_i)-\psi(\bar x)-\psi'(\bar x)(x_i-\bar x)\bigr)\in\Bigl[-\tfrac12C_\psi V,\ \tfrac12C_\psi V\Bigr].
\end{equation*}
Since $\sum_i\mu_i(x_i-\xlo)(\xhi-x_i)\ge0$, expanding gives $V\le(\xhi-\bar x)(\bar x-\xlo)\le w^{2}/4$, and $|e|\le C_\psi w^{2}/8$.
\item If $\xlo<0<\xhi$, the hull of the graph of the rectifier is the triangle with the vertices $(\xlo,0)$, $(0,0)$ and $(\xhi,\xhi)$. It is bounded above by the chord $v\le\xhi(x-\xlo)/(\xhi-\xlo)$ and below by $v\ge\max\{0,x\}$. The difference between the chord and the rectifier is largest at $x=0$, where it equals $\xhi(-\xlo)/w\le w/4$. If the interval does not contain $0$, the rectifier is affine on it, the hull is a segment of the graph and $e=0$.\qedhere
\end{enumerate}
\end{proof}

\begin{proof}[Proof of Corollary~\ref{cor:gated}]
The two parts are proved in order.
\begin{enumerate}[label=\normalfont(\roman*), leftmargin=*]
\item The quadratic node gives $\bar u=Y[x,a_1]=\bar x\bar a_1+\Sigma[x,a_1]$. The scores of the softmax node have the first moments $(\bar x,0)$, so Lemma~\ref{lem:softmax} gives $\bar a_1=\sigma_1(\bar x,0)+e_1$ with
\begin{equation*}
  e_1=d_1-(d_1+d_2)\,\sigma_1(\bar x,0)=d_1\sigma_2(\bar x,0)-d_2\sigma_1(\bar x,0).
\end{equation*}
Hence, $\bar u-\silu(\bar x)=\bar x\,e_1+\Sigma[x,a_1]$. The term $\bar xe_1$ is a difference of two numbers of the same sign with absolute values at most $|\bar x|D_1\sigma_2(\bar x,0)$ and $|\bar x|D_2\sigma_1(\bar x,0)$, so its absolute value is at most their maximum. Lemma~\ref{lem:moments} bounds $|\Sigma[x,a_1]|$ by $\tfrac12(\xhi-\xlo)\cdot\tfrac12(\ahi_1-\alo_1)$, which proves the bound~\eqref{eq:silu}.
\item The quadratic nodes give $\bar y_2=\bar x^{2}+\Sigma[x,x]$ and
\begin{equation*}
  \bar y_3=c_1\bar x+c_2(\bar x\bar y_2+\Sigma[x,y_2])=\kappa(\bar x)+c_2(\bar x\,\Sigma[x,x]+\Sigma[x,y_2]).
\end{equation*}
Write
\begin{equation*}
  \bar u-\gelu_{\tanh}(\bar x)=\Sigma[x,a_1]+\bar x\bigl(\bar a_1-\sigma_1(\bar y_3,0)\bigr)+\bar x\bigl(\sigma_1(\bar y_3,0)-\sigma_1(\kappa(\bar x),0)\bigr).
\end{equation*}
The middle term is bounded as in part~(i) with $\bar y_3$ in place of $\bar x$. The logistic function has a derivative of at most $\tfrac14$, so the last term is at most $\tfrac14|\bar x|\,|\bar y_3-\kappa(\bar x)|$ in absolute value, which gives the bound~\eqref{eq:gelu}.\qedhere
\end{enumerate}
\end{proof}

\begin{proof}[Proof of Theorem~\ref{thm:telescope}]
The two parts are proved in order.
\begin{enumerate}[label=\normalfont(\roman*), leftmargin=*]
\item By definition,
\begin{equation*}
  \Gamma_K(\bar v_0,\dots,\bar v_K)=\bar v_K=\bar\varphi
\end{equation*}
and $\Gamma_0(\bar v_0)=\varphi(\bar\delta)$. For $k\ge1$, the parents of node $k$ are among the nodes $0,\dots,k-1$, and computing node $k$ exactly from their first moments gives $f_k(\bar v_{\pa(k)})=\bar v_k-e_k$, so
\begin{equation*}
  \Gamma_{k-1}\bigl(\bar v_0,\dots,\bar v_{k-1}\bigr)=\Gamma_k\bigl(\bar v_0,\dots,\bar v_{k-1},\bar v_k-e_k\bigr).
\end{equation*}
Summing $\Gamma_k(\bar v_0,\dots,\bar v_k)-\Gamma_{k-1}(\bar v_0,\dots,\bar v_{k-1})$ over $k=1,\dots,K$ telescopes to $\bar\varphi-\varphi(\bar\delta)$, which gives the identity~\eqref{eq:telescope}.
\item The fundamental theorem of calculus along the segment from $\bar v_k-e_k$ to $\bar v_k$ gives
\begin{equation*}
  \Gamma_k\bigl(\bar v_0,\dots,\bar v_k\bigr)-\Gamma_k\bigl(\bar v_0,\dots,\bar v_{k-1},\bar v_k-e_k\bigr)=\int_0^1\lambda_k(\theta)\,e_k\,d\theta,
\end{equation*}
and part~(i) gives the integral form~\eqref{eq:telescope2}.\qedhere
\end{enumerate}
\end{proof}

\begin{proof}[Proof of Theorem~\ref{thm:depth}]
The three parts are proved in order.
\begin{enumerate}[label=\normalfont(\roman*), leftmargin=*]
\item By~\eqref{eq:C1}, $\bar\delta\in\D$, so $\varphi(\bar\delta)\le\pstar$. By the telescoping identity~\eqref{eq:telescope} and the Lipschitz constants,
\begin{equation*}
  \bar\varphi\le\varphi(\bar\delta)+\sum_kG_k\|e_k\|\le\pstar+\sum_kG_k\varepsilon_k
\end{equation*}
at every feasible point, and maximizing over the feasible points gives the upper bound of~\eqref{eq:depthbound}. The lower bound is Proposition~\ref{prop:sound}.
\item For a softmax node, the term of the identity is $\int_0^1\lambda_k(\theta)e_k\,d\theta$, and Lemma~\ref{lem:softmax}(iii) with $\lambda=\lambda_k(\theta)$ bounds the integrand by the knapsack value with the weights $\pos{\lambda_{k,j}(\theta)-\lambda_k(\theta)\sigma(\bar s)}$. The knapsack value is nondecreasing in its weights, so the integrand is at most $\KN(\chi_k,D_k,D_{\mathrm{tot},k})$.
\item Every certified interval contains the nominal value of its scalar, because $0\in\D$, and has width at most $C\rho$. Therefore, the first moment of every lifted scalar, and hence of every node, lies within $C\rho$ of its nominal value. We bound the defects and the sensitivities in turn, writing $C'$ and $C''$ for constants that do not depend on $\rho$ or on the feasible point.

\emph{Defects.} Every variance of a lifted scalar is at most $C^{2}\rho^{2}/4$ by Lemma~\ref{lem:moments}(i), and $\nu=\tr\Sigma[\delta,\delta]\le\bar\rho^{2}$ by Lemma~\ref{lem:moments}(ii). A scalar affine expression $x=\sum_lE_lw_l+E_0\delta$ has a standard deviation of at most
\begin{equation*}
  \sum_l|E_l|\Sigma[w_l,w_l]^{1/2}+\|E_0\|\,\nu^{1/2}=O(\rho),
\end{equation*}
by the triangle inequality for the seminorm $x\mapsto\Sigma[x,x]^{1/2}$. Lemma~\ref{lem:quad}, then, gives $\varepsilon_k=O(\rho^{2})$ for quadratic nodes, and Lemma~\ref{lem:mixing} for mixing nodes, since the attention intervals have widths $O(\rho)$ by Lemma~\ref{lem:intervals}(ii). Lemma~\ref{lem:norm} gives the same for normalization, since $f(\bar y)$, $\bar r$ and $\rlo$ stay above half the nominal root for small $\rho$. For a softmax node, the log-attention widths satisfy $w_j\le2\Delta=O(\rho)$ by Lemma~\ref{lem:intervals}(ii), so $D_j\le\tfrac18e^{\thi_j}w_j^{2}=O(\rho^{2})$ by the secant bound~\eqref{eq:Dj}, and Lemma~\ref{lem:softmax}(ii) gives $\varepsilon_k=O(\rho^{2})$. Every set $\mathcal H_{k,i}$ lies in the band of half-height $C_{\mathcal H}w_i^{2}$ around its graph, so the defects of smooth univariate nodes are at most $C_{\mathcal H}C^{2}\rho^{2}$, as Lemma~\ref{lem:univ}(i) shows for convex hulls.

\emph{Sensitivities.} The smooth univariate functions are three times continuously differentiable by definition, and the other maps $f_l$ are infinitely differentiable wherever the roots are positive, which holds on a neighbourhood of the nominal execution. Hence, the continuations $\Gamma_k$ are twice continuously differentiable on a neighbourhood $\mathcal O$ of the nominal execution. The points $(\bar v_0,\dots,\bar v_{k-1},\bar v_k-\theta e_k)$ lie within $C\rho+O(\rho^{2})$ of the nominal execution, and the values that the continuations compute from them lie within $C'\rho$ of the nominal values. For $\rho\le\rho_0$, all of them lie in $\mathcal O$, and $\|\lambda_k(\theta)-\lambda^{0}_k\|\le C''\rho$.

\emph{Combination.} For $\rho\le\rho_0$, the continuations are continuously differentiable along the segments, and the integral form~\eqref{eq:telescope2} gives
\begin{equation*}
  \bar\varphi-\varphi(\bar\delta)=\sum_k\lambda^{0}_ke_k+\sum_k\int_0^1\bigl(\lambda_k(\theta)-\lambda^{0}_k\bigr)e_k\,d\theta\le\sum_k\lambda^{0}_ke_k+C''\rho\sum_k\varepsilon_k .
\end{equation*}
The last sum is $O(\rho^{3})$, and $\varphi(\bar\delta)\le\pstar$, which gives the first inequality of~\eqref{eq:depthasym}. The second follows from
\begin{equation*}
  \lambda^{0}_ke_k\le\|\lambda^{0}_k\|\,\varepsilon_k,
\end{equation*}
and the right side is at most $K_2\rho^{2}$ for some $K_2$. For a softmax node, Lemma~\ref{lem:softmax}(iii) with $\lambda=\lambda^{0}_k$ bounds $\lambda^{0}_ke_k$ by the knapsack value with the weights $\pos{\lambda^{0}_{k,j}-\lambda^{0}_k\sigma(\bar s)}$, which lie within $O(\rho)$ of $\chi^{0}_{k,j}$ since $\sigma(\bar s)=a^{0}+O(\rho)$. The knapsack value is Lipschitz in its weights with constant $\sum_jD_j=O(\rho^{2})$ in the maximum norm, so this value is at most $\KN(\chi^{0}_k,D_k,D_{\mathrm{tot},k})+O(\rho^{3})$.\qedhere
\end{enumerate}
\end{proof}

\begin{proof}[Proof of Proposition~\ref{prop:tighten}]
The three parts are proved in order.
\begin{enumerate}[label=\normalfont(\roman*), leftmargin=*]
\item Proceed by induction over the topological order. The attention, log-attention and normalizer intervals derived from certified score intervals are certified by Lemma~\ref{lem:intervals}(i). The relaxation of the ancestors of a lifted scalar or a score $w_l$, with certified intervals for all of them, is the coupled relaxation of a network whose specification is $\pm w_l$. By Proposition~\ref{prop:sound}, its value bounds $\pm w_l$ over $\D$, so the computed interval is certified, and so is its intersection with the current interval. The logarithm of a certified attention interval is certified for the log-attention, since $t_j=\log a_j$.
\item Proceed again by induction over the topological order. By the induction hypothesis and Lemma~\ref{lem:intervals}(ii), all intervals of the ancestors of $w_l$ have widths of order $\rho$, so Theorem~\ref{thm:depth}(iii) applies to the subnetwork, and the computed maximum exceeds $\max_{\D}w_l$ by $O(\rho^{2})$. By Taylor's theorem,
\begin{equation*}
  \max_{\|\delta\|\le\rho}w_l(\delta)=w_l(0)+\rho\|\nabla w_l(0)\|+O(\rho^{2}),
\end{equation*}
and the same holds for the minimum with the opposite sign. The computed width is, therefore, $2\rho\|\nabla w_l(0)\|+O(\rho^{2})$, as is the width of the exact range.
\item The attention weights are lifted scalars, so by part~(ii) their tightened intervals have widths $2\rho\|\nabla a_j(0)\|+O(\rho^{2})$ and endpoints $a^{0}_j+O(\rho)$. Hence, since $\nabla t_j=\nabla a_j/a_j$,
\begin{equation*}
  \log\frac{\ahi_j}{\alo_j}=\frac{\ahi_j-\alo_j}{a^{0}_j}+O(\rho^{2})=2\rho\|\nabla t_j(0)\|+O(\rho^{2}),
\end{equation*}
and the log-attention width is at most this number. It is also at least the width $2\rho\|\nabla t_j(0)\|+O(\rho^{2})$ of the exact range of $t_j$, because the interval is certified.\qedhere
\end{enumerate}
\end{proof}

\begin{proof}[Proof of Proposition~\ref{prop:affine}]
The two parts are proved in order.
\begin{enumerate}[label=\normalfont(\roman*), leftmargin=*]
\item Since $\ell_w\le w\le u_w$ on $\D$, the returned interval contains the range of $w$. Since $u_w\le\ell_w+C\rho^{2}\le w+C\rho^{2}$ and $\ell_w\ge u_w-C\rho^{2}\ge w-C\rho^{2}$ on $\D$,
\begin{equation*}
  \max_{\D}u_w\le\max_{\D}w+C\rho^{2},
  \qquad
  \min_{\D}\ell_w\ge\min_{\D}w-C\rho^{2}.
\end{equation*}
\item Consider an operation $f$ whose arguments have certified intervals of width at most $\omega$, with affine bounds
\begin{equation*}
  \alpha^\top x+\beta^{-}\le f(x)\le\alpha'^\top x+\beta^{+}
\end{equation*}
on the box of these intervals, a gap
\begin{equation*}
  (\alpha'-\alpha)^\top x+\beta^{+}-\beta^{-}\le C'\omega^{2}
\end{equation*}
on the box and coefficients bounded by $A$. In forward mode, suppose that every argument $x_p$ has affine bounds $\ell_p\le x_p(\delta)\le u_p$ on $\D$, with $u_p-\ell_p\le C_p\rho^{2}$ and bounded coefficients. Write $u_p=x_p+a_p$ and $\ell_p=x_p-b_p$ with $a_p,b_p\ge0$. The functions
\begin{equation*}
  u_f=\sum_p\bigl(\pos{\alpha'_p}u_p-\pos{-\alpha'_p}\ell_p\bigr)+\beta^{+},
  \qquad
  \ell_f=\sum_p\bigl(\pos{\alpha_p}\ell_p-\pos{-\alpha_p}u_p\bigr)+\beta^{-}
\end{equation*}
are affine in $\delta$ with bounded coefficients, and they satisfy $\ell_f\le f(x(\delta))\le u_f$. Their difference is
\begin{equation*}
  u_f-\ell_f\le(\alpha'-\alpha)^\top x+\beta^{+}-\beta^{-}+\sum_p\bigl(|\alpha'_p|+|\alpha_p|\bigr)(a_p+b_p)\le C'\omega^{2}+2A\sum_pC_p\rho^{2},
\end{equation*}
because $x(\delta)$ lies in the box of the intervals. The interval of $x_p$ has width at most $\max_{\D}u_p-\min_{\D}\ell_p$, which is $O(\rho)$ since the coefficients are bounded, so $\omega=O(\rho)$. The coordinates of the input are their own affine bounds, and induction over the topological order gives affine bounds with gaps $O(\rho^{2})$ for every lifted scalar.

In backward mode, the upper bound of $w$ is obtained by substituting, from $w$ back to the input, each operation by one of its two affine bounds, chosen by the sign of its current coefficient, with the intervals of its arguments computed earlier. Each substitution adds the current coefficient times the gap of the chosen bound at the true arguments, which is at most $C'\omega^{2}=O(\rho^{2})$. The coefficients are products of bounded slopes along the paths of the network, so $u_w(\delta)-w(\delta)=O(\rho^{2})$ uniformly on $\D$, and likewise $w(\delta)-\ell_w(\delta)=O(\rho^{2})$.\qedhere
\end{enumerate}
\end{proof}

\begin{proof}[Proof of Corollary~\ref{cor:kinks}]
The two parts are proved in order.
\begin{enumerate}[label=\normalfont(\roman*), leftmargin=*]
\item The interval of the argument of a kink contains its nominal value and has width at most $C\rho$. For $\rho<\gamma/C$, every point of it lies within distance less than $\gamma$ of the nominal value, so the interval does not contain a breakpoint. The kink is, then, affine on the interval, its hull is a segment of its graph and its defect vanishes. The continuations evaluate the kink only at points within the certified intervals of its argument, where it is affine, so they are as smooth as without the kink, and Theorem~\ref{thm:depth}(iii) applies.
\item If the interval contains the breakpoint, Lemma~\ref{lem:univ}(ii) bounds the defect by $w/4=O(\rho)$, and the bound~\eqref{eq:depthbound} is of first order.\qedhere
\end{enumerate}
\end{proof}

The proofs of the results of Section~\ref{sec:constant} are written for a ball, so that $u=g/\|g\|$ and $\bar\rho=\rho$, and the changes for products of balls and boxes are indicated where they arise. For a feasible point, $\hat\nu=\nu/\rho^{2}$ is the scaled variance of the input. Two expansions are used repeatedly. Let $H=\nabla^{2}\varphi(0)$, and write a first moment of the input as $\bar\delta=\rho(u+\varpi)$. The input constraint~\eqref{eq:C1} gives $\|u+\varpi\|^{2}+\hat\nu\le1$, that is, $u^\top\varpi\le-\tfrac12(\|\varpi\|^{2}+\hat\nu)$. Taylor's theorem, then, gives
\begin{equation}\label{eq:firstcost}
  \varphi(\bar\delta)-\varphi(\rho u)\le-\frac{\rho\|g\|}{2}\bigl(\|\varpi\|^{2}+\hat\nu\bigr)+2\|H\|\rho^{2}\|\varpi\|+C\rho^{3},
\end{equation}
because $\rho g^\top\varpi=\rho\|g\|u^\top\varpi$ and $\|\varpi\|\le2$, and the quadratic terms differ by at most
\begin{equation*}
  \|H\|\rho^{2}\bigl(\|\varpi\|+\tfrac12\|\varpi\|^{2}\bigr).
\end{equation*} Maximizing the right side over $\|\varpi\|$ with $\hat\nu=0$ gives $\pstar-\varphi(\rho u)\le C\rho^{3}$. For a product of balls, the expansion~\eqref{eq:firstcost} holds block by block. For a box whose gradient coordinates are all nonzero, $\pstar=\varphi(\rho u)$ for small $\rho$, and a deviation of $\bar\delta$ from the vertex $\rho u$ costs an amount of first order in the deviation.

\begin{proof}[Proof of Lemma~\ref{lem:varcost}]
Write $\rho_j=\rho\hat\rho_j$, $\nu_j=\tr\Sigma[\delta_j,\delta_j]$ and $\bar\rho=\rho(\sum_j\hat\rho_j^{2})^{1/2}$. Since
\begin{equation*}
  \tr Y[\delta_j,\delta_j]=\|\bar\delta_j\|^{2}+\nu_j\le\rho_j^{2},
\end{equation*}
we have
\begin{equation*}
  \|\bar\delta_j\|\le(\rho_j^{2}-\nu_j)^{1/2}\le\rho_j-\nu_j/(2\rho_j),
\end{equation*}
so $\gamma_j=\rho_j-\|\bar\delta_j\|\ge\nu_j/(2\rho_j)$. Let $C_1$ and $C_2$ bound the Lipschitz constant of $\nabla\varphi$ and the norm of $\nabla^{2}\varphi$ near $0$. For $\rho$ small,
\begin{equation*}
  \|\nabla_j\varphi(\bar\delta)\|\ge\|g_j\|-C_1\bar\rho>0.
\end{equation*}
Let
\begin{equation*}
  u_j=\nabla_j\varphi(\bar\delta)/\|\nabla_j\varphi(\bar\delta)\|
\end{equation*}
and $\delta'_j=\bar\delta_j+\gamma_ju_j$. Then, $\|\delta'_j\|\le\rho_j$, so $\delta'\in\D$, and by Taylor's theorem
\begin{equation*}
  \pstar\ge\varphi(\delta')\ge\varphi(\bar\delta)+\sum_j\gamma_j\|\nabla_j\varphi(\bar\delta)\|-\tfrac12C_2\sum_j\gamma_j^{2}\ge\varphi(\bar\delta)+\sum_j\gamma_j\bigl(\|g_j\|-C_1\bar\rho-\tfrac12C_2\bar\rho\bigr),
\end{equation*}
since $\gamma_j\le\bar\rho$. For $\rho$ small, the bracket is positive, and $\gamma_j\ge\nu_j/(2\rho\hat\rho_j)$ gives the bound~\eqref{eq:varcost}. For a box, let
\begin{equation*}
  \delta'_i=\omega_i\operatorname{sign}\partial_i\varphi(\bar\delta).
\end{equation*}
The move $|\delta'_i-\bar\delta_i|$ is at least $\gamma_i=\omega_i-|\bar\delta_i|$, while
\begin{equation*}
  \Sigma[\delta_i,\delta_i]\le\omega_i^{2}-\bar\delta_i^{2}\le2\omega_i\gamma_i,
\end{equation*}
and the same expansion applies.
\end{proof}

\begin{proof}[Proof of Proposition~\ref{prop:local}]
We prove that, at every optimal point,
\begin{equation*}
  \tr\Sigma[\delta,\delta]\le C\rho^{3},
  \qquad
  \|\bar\delta-\rho u\|\le C\rho^{3/2},
  \qquad
  |\bar w-w(0)-\rho J_wu|\le C\rho^{3/2}.
\end{equation*}
As in the proof of Theorem~\ref{thm:depth}(iii), every feasible point has defects $\|e_k\|\le C\rho^{2}$ and sensitivities $\|\lambda_k(\theta)\|\le C$, so the telescoping identity~\eqref{eq:telescope2} gives $|\bar\varphi-\varphi(\bar\delta)|\le C_1\rho^{2}$. At an optimal point, $\bar\varphi=r\ge\pstar$, and hence $\varphi(\bar\delta)\ge\pstar-C_1\rho^{2}$. Lemma~\ref{lem:varcost} gives $\varphi(\bar\delta)\le\pstar-(\|g\|/(2\rho)-C)\nu$, so $\nu\le4C_1\rho^{3}/\|g\|$ for $\rho\le\|g\|/(4C)$. By Taylor's theorem,
\begin{equation*}
  |\varphi(\delta)-\varphi(0)-g^\top\delta|\le C_2\rho^{2}
\end{equation*}
on the ball, and $\pstar\ge\varphi(\rho u)$, so
\begin{equation*}
  g^\top\bar\delta\ge\varphi(\bar\delta)-\varphi(0)-C_2\rho^{2}\ge\rho\|g\|-(C_1+2C_2)\rho^{2}.
\end{equation*}
Since $\|\bar\delta\|\le\rho$, it follows that $\|\bar\delta-\rho u\|^{2}\le2\rho^{2}-2\rho u^\top\bar\delta\le2(C_1+2C_2)\rho^{3}/\|g\|$. For a product of balls, every block contributes a nonnegative amount $\rho_j\|g_j\|-g_j^\top\bar\delta_j$ to $\rho g^\top u-g^\top\bar\delta$, and the same argument applies to each block. For a box, it gives $|\bar\delta_i-\rho u_i|\le C\rho^{2}/|g_i|$.

Let $w$ be a lifted scalar. The telescoping identity for the network formed by $w$ and its ancestors, with the specification $w$, gives $|\bar w-w(\bar\delta)|\le C_3\rho^{2}$, and Taylor's theorem gives $|w(\bar\delta)-w(0)-J_w\bar\delta|\le C_4\rho^{2}$. Hence,
\begin{equation*}
  |\bar w-w(0)-\rho J_wu|\le(C_3+C_4)\rho^{2}+\|J_w\|\,\|\bar\delta-\rho u\|\le C\rho^{3/2},
\end{equation*}
and affine expressions follow by linearity. Adding valid constraints shrinks the feasible set and keeps $r\ge\pstar$, so the argument applies to such relaxations as well.
\end{proof}

\begin{proof}[Proof of Corollary~\ref{cor:inputnodes}]
The two parts are proved in order.
\begin{enumerate}[label=\normalfont(\roman*), leftmargin=*]
\item Let the factors be $x_1=A_1\delta+c_1$ and $x_2=A_2\delta+c_2$. By Lemma~\ref{lem:quad}, the defect is
\begin{equation*}
  e=\langle M,\Sigma[x_1,x_2]\rangle=\langle M,A_1\Sigma[\delta,\delta]A_2^\top\rangle,
\end{equation*}
so $|e|\le\|M\|\,\|A_1\|\,\|A_2\|\,\nu\le C\rho^{3}$ by Proposition~\ref{prop:local}. A quadratic form of one affine function of the input is the same case.
\item Let $y=A\delta+c$. By Lemma~\ref{lem:norm},
\begin{equation*}
  0\le e_r=\frac{\tr\bigl(P\Sigma[y,y]P\bigr)/d-\Sigma[r,r]}{\bar r+f(\bar y)}\le\frac{\|A\|^{2}\nu}{2d\,f(\bar y)}\le C\rho^{3},
\end{equation*}
since $f(\bar y)\ge r^{0}/2$ for small $\rho$. The inequality $e_r\ge0$ also gives
\begin{equation*}
  \Sigma[r,r]\le\tr(P\Sigma[y,y]P)/d\le\|A\|^{2}\nu/d\le C\rho^{3}.
\end{equation*}
The interval diagonals give $\tr\Sigma[\hat z,\hat z]\le C\rho^{2}$, and Lemma~\ref{lem:norm} gives
\begin{equation*}
  \|e_{\hat z}\|\le(\Sigma[r,r]\tr\Sigma[\hat z,\hat z])^{1/2}/\rlo\le C\rho^{5/2}.\qedhere
\end{equation*}
\end{enumerate}
\end{proof}

\begin{proof}[Proof of Corollary~\ref{cor:onedim}]
Let $\varphi'(0)>0$, so that $u=1$, and fix an optimal point. The interval $[-\rho,\rho]$ is a box, and the proof of Proposition~\ref{prop:local} gives $\rho-\bar\delta\le C\rho^{2}$ and
\begin{equation*}
  \Sigma[\delta,\delta]\le\rho^{2}-\bar\delta^{2}\le2\rho(\rho-\bar\delta)\le C\rho^{3}.
\end{equation*}
For a scalar $x$ with a certified interval, the telescoping identity of its ancestors and Taylor's theorem give
\begin{equation*}
  \bar x=x(\bar\delta)+O(\rho^{2})=x(\rho)+O(\rho^{2}).
\end{equation*}
If $x'(0)\neq0$, then $x$ is strictly monotone on $[-\rho,\rho]$ for small $\rho$, so $x(\rho)$ is an end of its exact range, and by assumption the corresponding end of the certified interval lies within $C\rho^{2}$ of it. One factor of $(\vhi_x-\bar x)(\bar x-\vlo_x)$ is, then, $O(\rho^{2})$ and the other $O(\rho)$. If $x'(0)=0$, the exact range and the interval have widths $O(\rho^{2})$. In both cases, the interval diagonal gives $\Sigma[x,x]=O(\rho^{3})$ for every lifted scalar. The standard deviation of an affine expression is at most the corresponding combination of standard deviations, so the same holds for every affine expression of $\xi$. The secant slack of every key satisfies
\begin{equation*}
  0\le d_j\le\tfrac12e^{\thi_j}(\thi_j-t_j)(t_j-\tlo_j)=O(\rho^{3}),
\end{equation*}
and the proof of Lemma~\ref{lem:univ}(i) bounds the defect of a smooth univariate coordinate by
\begin{equation*}
  \tfrac12\sup|\psi''|(\xhi_i-\bar x_i)(\bar x_i-\xlo_i)=O(\rho^{3}).
\end{equation*}
By Lemmas~\ref{lem:quad} to~\ref{lem:univ}, every defect is $O(\rho^{3})$, and the telescoping identity gives
\begin{equation*}
  \rc-\pstar=\bar\varphi-\pstar\le\bar\varphi-\varphi(\bar\delta)=\sum_k\int_0^1\lambda_k(\theta)e_k\,d\theta=O(\rho^{3}).
\end{equation*}
\end{proof}

\begin{proof}[Proof of Theorem~\ref{thm:limit}]
We prove the bounds $\limsup(r-\pstar)/\rho^{2}\le K^{\star}$, the limit~\eqref{eq:limit} and the expansion $r-\pstar=K^{\star}\rho^{2}+O(\rho^{3})$ in four steps. For a feasible point, let $\hat\Sigma=\Sigma/\rho^{2}$, let $\hat d_j=d_j/\rho^{2}$ with $d_j=\bar a_j-e^{t_j}$ for the keys of the softmax nodes, and let $\hat d_i=(\bar v_i-\psi(\bar x_i))/\rho^{2}$ for the coordinates of the smooth univariate nodes. Let $F(\hat\Sigma,\hat d)=\sum_k\lambda^{0}_k\hat e_k$ be the objective of the limit program.

\emph{Step 1, the scaled telescoping identity.} The scaled quantities are bounded. The diagonal entries of $\hat\Sigma$ on lifted scalars are at most the squared widths over $4\rho^{2}$ by Lemma~\ref{lem:moments}(i), $\tr\hat\Sigma[\delta,\delta]\le1$, and $\hat\Sigma\in\Kpsd$ bounds the other entries. The slacks satisfy $0\le d_j\le D_j=O(\rho^{2})$ by Lemma~\ref{lem:softmax} and the secant bound~\eqref{eq:Dj}, and $|\bar v_i-\psi(\bar x_i)|=O(\rho^{2})$ by Lemma~\ref{lem:univ}(i). By Lemmas~\ref{lem:quad},~\ref{lem:softmax} and~\ref{lem:norm}, the defects are
\begin{equation*}
\begin{gathered}
  e=\bigl\langle Q,\Sigma[x,x]\bigr\rangle,
  \qquad
  e_r=\frac{\tr\bigl(P\Sigma[y,y]P\bigr)/d-\Sigma[r,r]}{\bar r+f(\bar y)},\\
  e_{\hat z}=-\frac{\Sigma[\hat z,r]}{\bar r},
  \qquad
  e=d-\bigl(\mathbf 1^\top d\bigr)\sigma(\bar s),
\end{gathered}
\end{equation*}
with $\bar r+f(\bar y)=2r^{0}+O(\rho)$, $\bar r=r^{0}+O(\rho)$ and $\sigma(\bar s)=a^{0}+O(\rho)$. Hence, $e_k=\rho^{2}\hat e_k+O(\rho^{3})$ for every node, with the scaled defects~\eqref{eq:scaleddefects}. With $\|\lambda_k(\theta)-\lambda^{0}_k\|\le C\rho$, as in the proof of Theorem~\ref{thm:depth}(iii), the telescoping identity gives, for every feasible point,
\begin{equation}\label{eq:scaledtele}
  \bar\varphi-\varphi(\bar\delta)=\rho^{2}F(\hat\Sigma,\hat d)+O(\rho^{3}).
\end{equation}
The same argument for the network formed by a node $v$ and its ancestors, with the specification $v$, gives $\bar v-v(\bar\delta)=O(\rho^{2})$.

\emph{Step 2, part~(i).} Let $\rho_n\to0$ and choose optimal points along which $(r-\pstar)/\rho_n^{2}$ tends to its limit superior. By Step~1, a subsequence of the scaled quantities converges to some $(\hat\Sigma,\hat d)$. We show that it is feasible for the limit program. Constraint~\eqref{eq:A1} holds because $\Kpsd$ is closed and $\tr\Sigma[\delta,\delta]\le C\rho^{3}$ by Proposition~\ref{prop:local}. For~\eqref{eq:A2}, let $x$ carry an interval diagonal. Then, $\Sigma[x,x]\le(\vhi_x-\bar x)(\bar x-\vlo_x)$, and by Proposition~\ref{prop:local} and the ends~\eqref{eq:ends},
\begin{equation*}
  \frac{\vhi_x-\bar x}{\rho}\to\hat v^{+}_x-J_xu,
  \qquad
  \frac{\bar x-\vlo_x}{\rho}\to\hat v^{-}_x+J_xu,
\end{equation*}
so $\hat\Sigma[x,x]\le b_x$ in the limit. Constraint~\eqref{eq:A3} holds at every feasible point before scaling, since $e_r\ge0$ by Lemma~\ref{lem:norm}. For~\eqref{eq:A4}, Lemma~\ref{lem:softmax} gives
\begin{equation*}
  \tau=\lse(\bar s)-\log(1-\mathbf 1^\top d)=\lse(\bar s)+O(\rho^{2}),
\end{equation*}
so the log-attention $t_j=\bar s_j-\tau$ is localized like a lifted scalar, $t_j=t_j(0)+\rho J_{t_j}u+O(\rho^{3/2})$. The secant gives
\begin{equation*}
  0\le d_j\le\ell_j(t_j)-e^{t_j}=\tfrac12e^{\zeta}(\thi_j-t_j)(t_j-\tlo_j)
\end{equation*}
for some $\zeta$ in the interval, and $e^{\zeta}\to a^{0}_j$, so $\hat d_j\le\tfrac12a^{0}_jb_{t_j}$ in the limit. For a smooth univariate coordinate, the proof of Lemma~\ref{lem:univ}(i) shows that $\bar v_i-\psi(\bar x_i)$ lies between $\tfrac12V\inf\psi''$ and $\tfrac12V\sup\psi''$ over the interval, for some $V$ with $0\le V\le(\xhi_i-\bar x_i)(\bar x_i-\xlo_i)$. Since $\inf\psi''$ and $\sup\psi''$ tend to $\psi''(x_i(0))$, the limit of $\hat d_i$ lies between $0$ and $\tfrac12\psi''(x_i(0))b_{x_i}$.

Hence, $(\hat\Sigma,\hat d)$ is feasible, and by the scaled identity~\eqref{eq:scaledtele} and $\varphi(\bar\delta)\le\pstar$,
\begin{equation*}
  \limsup_{\rho\to0}\frac{r-\pstar}{\rho^{2}}\le\lim_{n\to\infty}\Bigl(F(\hat\Sigma_n,\hat d_n)+O(\rho_n)\Bigr)=F(\hat\Sigma,\hat d)\le K^{\star}.
\end{equation*}

\emph{Step 3, part~(ii).} The feasible set of the limit program contains $0$ and is compact, since~\eqref{eq:A2} bounds the diagonal of $\hat\Sigma$ on every lifted scalar. Let $(\hat\Sigma^{\star},\hat d^{\star})$ be optimal, fix $\eta\in(0,1)$ and let
\begin{equation*}
  (\hat\Sigma_\eta,\hat d_\eta)=(1-\eta)(\hat\Sigma^{\star},\hat d^{\star}).
\end{equation*}
We construct a feasible point of the relaxation with $\bar\delta=\rho u$, $\Sigma=\rho^{2}\hat\Sigma_\eta$ and slacks $d=\rho^{2}\hat d_\eta$. Since $\hat\Sigma^{\star}[\delta,\delta]=0$, the input has no variance, and $\tr Y[\delta,\delta]=\rho^{2}$, so~\eqref{eq:C1} holds. In topological order, the first moments of the lifted scalars are defined from those of their parents and from $\Sigma$ by the equalities of the relaxation. A quadratic node receives its lifted value~\eqref{eq:liftq}. A softmax node receives
\begin{equation*}
  \tau=\lse(\bar s)-\log\Bigl(1-\sum_jd_j\Bigr),
  \qquad
  t_j=\bar s_j-\tau,
  \qquad
  \bar a_j=e^{t_j}+d_j .
\end{equation*}
A root receives
\begin{equation*}
  \bar r=(f(\bar y)^{2}+\tr(P\Sigma[y,y]P)/d-\Sigma[r,r])^{1/2},
\end{equation*}
a division $\bar{\hat z}=(P\bar y-\Sigma[\hat z,r])/\bar r$, and a coordinate of a smooth univariate node $\bar v_i=\psi(\bar x_i)+d_i$. The moment matrix with these first moments and the covariance $\Sigma$ is positive semidefinite, because $\Sigma$ is. We check the remaining constraints for small $\rho$.

Every defect of this point equals $\rho^{2}\hat e_k(\hat\Sigma_\eta,\hat d_\eta)+O(\rho^{3})$, by the computation of Step~1. The telescoping identities of the subnetworks, therefore, give
\begin{equation*}
  \bar x=x(\rho u)+O(\rho^{2})=x(0)+\rho J_xu+O(\rho^{2})
\end{equation*}
for every scalar $x$ with a certified interval, the log-attentions and the normalizers included. Both factors of $b_x$ are nonnegative and $b_x>0$, so both are positive, and $\bar x$ lies strictly inside its interval. The interval diagonals hold, because
\begin{equation*}
  \Sigma[x,x]=(1-\eta)\rho^{2}\hat\Sigma^{\star}[x,x]\le(1-\eta)\rho^{2}b_x<\rho^{2}\bigl(b_x+o(1)\bigr)=\bigl(\vhi_x-\bar x\bigr)\bigl(\bar x-\vlo_x\bigr).
\end{equation*}
The equalities~\eqref{eq:C2} and~\eqref{eq:C4} hold by construction, and the inequality $\bar r\ge f(\bar y)$ holds because $\Sigma[r,r]\le\tr(P\Sigma[y,y]P)/d$ by~\eqref{eq:A3}. At a softmax node,
\begin{equation*}
  \sum_j\bar a_j=e^{-\tau}\sum_je^{\bar s_j}+\sum_jd_j=1,
\end{equation*}
the exponential cone holds since $d_j\ge0$, and $\sum_jd_j=O(\rho^{2})$ stays below $D_{\mathrm{tot}}$, which is of order $\rho$. The secant holds, because, with $\zeta$ in the log-attention interval as in Step~2,
\begin{equation*}
  d_j\le(1-\eta)\rho^{2}\,\tfrac12a^{0}_jb_{t_j}<\rho^{2}\bigl(\tfrac12a^{0}_jb_{t_j}+o(1)\bigr)=\tfrac12e^{\zeta}\bigl(\thi_j-t_j\bigr)\bigl(t_j-\tlo_j\bigr)=\ell_j(t_j)-e^{t_j}.
\end{equation*}
The smooth univariate nodes are treated in the same way. The point is, therefore, feasible, and the scaled identity~\eqref{eq:scaledtele} with $\pstar-\varphi(\rho u)\le C\rho^{3}$ gives
\begin{equation*}
  r-\pstar\ge\bar\varphi-\pstar\ge(1-\eta)K^{\star}\rho^{2}-C\rho^{3}.
\end{equation*}
Since $\eta$ is arbitrary,
\begin{equation*}
  \liminf_{\rho\to0}(r-\pstar)/\rho^{2}\ge K^{\star},
\end{equation*}
which together with part~(i) proves the limit~\eqref{eq:limit}.

\emph{Step 4, part~(iii).} Let the ends have errors $O(\rho^{2})$. For the upper bound, fix an optimal point and write $\bar\delta=\rho(u+\varpi)$. By Step~1 and Taylor's theorem, every first moment satisfies $\bar x=x(0)+\rho J_x(u+\varpi)+O(\rho^{2})$. The interval diagonals and the secants, therefore, bound $\hat\Sigma[x,x]$ by $b_x+O(\rho+\|\varpi\|)$ and $\hat d_j$ by $\tfrac12a^{0}_jb_{t_j}+O(\rho+\|\varpi\|)$. Let $\hat\Sigma'$ be $\hat\Sigma$ with the rows and columns of $\delta$ and of the roots whose arguments are forced to have zero variance by~\eqref{eq:A1} replaced by zero. It is positive semidefinite. The diagonal entries of the replaced rows are at most $\hat\nu$ for the input. The argument of a replaced root is an affine expression of the input, so its variance is $O((\rho+\hat\nu^{1/2})^{2})$, and the inequality $e_r\ge0$ bounds the variance of the root in the same way, as in the proof of Corollary~\ref{cor:inputnodes}. By Lemma~\ref{lem:moments}(iii), the replaced entries are, therefore, $O(\rho+\hat\nu^{1/2})$, and
\begin{equation*}
  F(\hat\Sigma,\hat d)\le F(\hat\Sigma',\hat d)+C(\rho+\hat\nu^{1/2}).
\end{equation*}
Moreover, $(\hat\Sigma',\hat d)$ satisfies the constraints of the limit program with the right sides of~\eqref{eq:A2}, \eqref{eq:A4} and of the constraints~\eqref{eq:A3} of the other roots increased by at most $\varepsilon=C(\rho+\|\varpi\|+\hat\nu^{1/2})$, while the constraints~\eqref{eq:A3} of the replaced roots hold with both sides zero. A coordinate of a smooth univariate node with $\psi''(x_i(0))=0$ has $\hat d_i=O(\rho)$, because $\sup|\psi''|=O(\rho)$ over its interval, and it is replaced by $0$ at a cost $C\rho$.

Let $V(\beta)$ be the value of the limit program with these right sides increased by $\beta$. The constraints are convex in $(\hat\Sigma,\hat d)$ and the objective is linear, so $V$ is concave. Strict feasibility makes $V$ finite on a neighbourhood of $\beta=0$, and a concave function is Lipschitz near every interior point of its domain~\citep[Theorem~10.4]{rockafellar1970convex}. Hence,
\begin{equation*}
  F(\hat\Sigma',\hat d)\le V(\varepsilon\mathbf 1)\le K^{\star}+C\varepsilon.
\end{equation*}
With the scaled identity~\eqref{eq:scaledtele}, the expansion~\eqref{eq:firstcost} and $\pstar\ge\varphi(\rho u)$,
\begin{equation*}
  r-\pstar\le\bar\varphi-\varphi(\rho u)\le K^{\star}\rho^{2}+C\rho^{2}\bigl(\rho+\|\varpi\|+\hat\nu^{1/2}\bigr)-\frac{\rho\|g\|}{2}\bigl(\|\varpi\|^{2}+\hat\nu\bigr)+C\rho^{3}.
\end{equation*}
The maximum of the right side over $\|\varpi\|\ge0$ and $\hat\nu\ge0$ is $K^{\star}\rho^{2}+O(\rho^{3})$. For the lower bound, take $\eta=C_0\rho$ in Step~3. With ends exact to $O(\rho^{2})$, the terms $o(1)$ of Step~3 are $O(\rho)$, and for $C_0$ large they are absorbed by the margins $\eta b_x$ and $\tfrac12\eta a^{0}_jb_{t_j}$, which are positive. Hence, $r-\pstar\ge(1-C_0\rho)K^{\star}\rho^{2}-C\rho^{3}$, which completes the proof of~\eqref{eq:limitrate}.

\emph{Products of balls and boxes.} For a product of balls, the expansion~\eqref{eq:firstcost} holds block by block, and the four steps apply without change. For a box whose gradient coordinates are all nonzero, $\rho u$ is the vertex with $u_i=\hat\omega_i\operatorname{sign}g_i$, and $\pstar=\varphi(\rho u)$ for small $\rho$. Steps~1 and~2 hold as written, with Proposition~\ref{prop:local} for a box. In Step~3, the point with $\bar\delta=\rho u$ and $\Sigma[\delta,\delta]=0$ satisfies~\eqref{eq:C1}, since $Y[\delta_i,\delta_i]=\omega_i^{2}$. In Step~4, let
\begin{equation*}
  \gamma_i=\omega_i-\bar\delta_i\operatorname{sign}g_i\ge0
\end{equation*}
and $\varpi=(\bar\delta-\rho u)/\rho$, so that
\begin{equation*}
  g^\top(\bar\delta-\rho u)=-\sum_i|g_i|\gamma_i\le-c\rho\|\varpi\|
\end{equation*}
with $c=\min_i|g_i|$, and
\begin{equation*}
  \nu\le\sum_i(\omega_i^{2}-\bar\delta_i^{2})\le2\rho\max_i\hat\omega_i\sum_i\gamma_i
\end{equation*}
by Lemma~\ref{lem:moments}(ii), so that $\hat\nu\le C\|\varpi\|$. Taylor's theorem, then, gives
\begin{equation*}
  \varphi(\bar\delta)-\varphi(\rho u)\le-c\rho\|\varpi\|+C\rho^{2}\|\varpi\|+C\rho^{3},
\end{equation*}
and the bound of Step~4 becomes
\begin{equation*}
  r-\pstar\le K^{\star}\rho^{2}+C\rho^{2}\bigl(\rho+\|\varpi\|^{1/2}\bigr)-\tfrac12c\rho\|\varpi\|+C\rho^{3}
\end{equation*}
for small $\rho$, since $\|\varpi\|$ is bounded. Its maximum over $\|\varpi\|\ge0$ is $K^{\star}\rho^{2}+O(\rho^{3})$, and the lower bound of Step~4 is unchanged.
\end{proof}

\begin{proof}[Proof of Corollary~\ref{cor:limit}]
The four parts are proved in order.
\begin{enumerate}[label=\normalfont(\roman*), leftmargin=*]
\item The intervals enter the limit program only through the budgets~\eqref{eq:budget}, which depend on the normalized ends. Over a ball, the exact range of $x$ has the ends $x(0)\pm\rho\|J_x\|+O(\rho^{2})$, so an interval method that is exact to first order has $\hat v^{\pm}_x=\|J_x\|$ and
\begin{equation*}
  b_x=\|J_x\|^{2}-(J_xu)^{2}=\|J_x\|^{2}\sin^{2}\vartheta_x .
\end{equation*}
\item Both factors of $b_x$ are nonnegative, so $b_x$ is nondecreasing in $\hat v^{+}_x$ and in $\hat v^{-}_x$, and so are the bounds~\eqref{eq:A4}. Larger budgets, in turn, enlarge the feasible set of the limit program and cannot decrease its value. Widening exact ends by $\mu$ times the width $2\rho\|J_x\|$ gives $\hat v^{\pm}_x=(1+2\mu)\|J_x\|$ and $b_x=(1+2\mu)^{2}\|J_x\|^{2}-(J_xu)^{2}$.
\item Let the input set be a ball, fix an optimal point and write $\bar\delta=\rho(u+\varpi)$, with $\hat\nu=\nu/\rho^{2}$. By Proposition~\ref{prop:local}, $\|\varpi\|$ and $\hat\nu$ tend to zero, so the bound
\begin{equation*}
  F(\hat\Sigma,\hat d)\le K^{\star}+C(\rho+\|\varpi\|+\hat\nu^{1/2})
\end{equation*}
of Step~4 of the proof of Theorem~\ref{thm:limit} holds for small $\rho$. Taylor's theorem, kept with its first-order term, gives
\begin{equation*}
  \varphi(\bar\delta)-\varphi(\rho u)\le\rho\|g\|u^\top\varpi+2\|H\|\rho^{2}\|\varpi\|+C\rho^{3},
\end{equation*}
as in~\eqref{eq:firstcost}. With the scaled identity~\eqref{eq:scaledtele} and $\pstar\ge\varphi(\rho u)$,
\begin{equation*}
  r-\pstar\le\bar\varphi-\varphi(\rho u)\le K^{\star}\rho^{2}+C_1\rho^{2}\bigl(\rho+\|\varpi\|+\hat\nu^{1/2}\bigr)+\rho\|g\|u^\top\varpi+C\rho^{3}.
\end{equation*}
Step~4 also gives $r-\pstar\ge K^{\star}\rho^{2}-C_2\rho^{3}$. Subtracting,
\begin{equation*}
  -\rho\|g\|u^\top\varpi\le C_3\rho^{2}\bigl(\|\varpi\|+\hat\nu^{1/2}\bigr)+C_4\rho^{3}.
\end{equation*}
The input constraint gives $-u^\top\varpi\ge\tfrac12x^{2}$ for $x=(\|\varpi\|^{2}+\hat\nu)^{1/2}$, and $\|\varpi\|+\hat\nu^{1/2}\le\sqrt2\,x$, so
\begin{equation*}
  \tfrac12\|g\|x^{2}\le\sqrt2\,C_3\rho x+C_4\rho^{2},
\end{equation*}
whence $x\le C_5\rho$. Hence,
\begin{equation*}
  \tr\Sigma[\delta,\delta]=\rho^{2}\hat\nu\le C_5^{2}\rho^{4}
\end{equation*}
and
\begin{equation*}
  \|\bar\delta-\rho u\|=\rho\|\varpi\|\le C_5\rho^{2}.
\end{equation*}
Inserting $x\le C_5\rho$ into the last inequality gives
\begin{equation*}
  \rho\|g\|-g^\top\bar\delta=-\rho\|g\|u^\top\varpi\le C\rho^{3},
\end{equation*}
which is nonnegative since $\|\bar\delta\|\le\rho$. Every lifted scalar $w$ has $\Sigma[w,w]\le C\rho^{2}$ by Lemma~\ref{lem:moments}(i), so Lemma~\ref{lem:moments}(iii) gives
\begin{equation*}
  |\Sigma[\delta_i,w]|\le(\Sigma[\delta_i,\delta_i]\,\Sigma[w,w])^{1/2}\le C\rho^{3}.
\end{equation*}
For a product of balls, let $\hat g_j=g_j/\|g_j\|$ and $\hat\nu_j=\tr\Sigma[\delta_j,\delta_j]/\rho_j^{2}$, and write $\bar\delta_j=\rho_j(\hat g_j+\varpi_j)$. Then,
\begin{equation*}
  g^\top(\bar\delta-\rho u)=\sum_j\rho_j\|g_j\|\hat g_j^\top\varpi_j,
\end{equation*}
each term is at most $-\tfrac12\rho_j\|g_j\|(\|\varpi_j\|^{2}+\hat\nu_j)$, and the same argument applies to every block, since every $g_j$ is nonzero.
\item By~\eqref{eq:C1}, $\bar\delta\in\D$, so $\varphi(\bar\delta)\le\pstar$. By the remark after~\eqref{eq:firstcost}, $\pstar-\varphi(\rho u)\le C\rho^{3}$, and by part~(iii) and Taylor's theorem,
\begin{equation*}
  |\varphi(\rho u)-\varphi(\bar\delta)|\le|g^\top(\rho u-\bar\delta)|+C\rho^{2}\|\bar\delta-\rho u\|/\rho+C\rho^{3}\le C\rho^{3}.
\end{equation*}
Hence, $0\le\pstar-\varphi(\bar\delta)\le C\rho^{3}$, and with Theorem~\ref{thm:limit}(iii),
\begin{equation*}
  r-\varphi(\bar\delta)=(r-\pstar)+(\pstar-\varphi(\bar\delta))=K^{\star}\rho^{2}+O(\rho^{3}).\qedhere
\end{equation*}
\end{enumerate}
\end{proof}

\begin{proof}[Proof of Corollary~\ref{cor:headconst}]
In the limit program of the coupled relaxation of the head, the scores and the values are quadratic and affine functions of the tokens, which are affine functions of the input. By~\eqref{eq:A1}, $\hat\Sigma$ vanishes on every affine function of the input, so the scaled defects of the score nodes, $\langle M,\hat\Sigma[z_i,z_j]\rangle$, and of the output node, $\sum_j\hat\Sigma[h_j(z_j),a_j]$, vanish. The nominal adjoint of the softmax node has the coordinates $h_j$, because the continuation $\Gamma_a=\sum_ja_jh_j(z_j)$ is linear in $a$. The objective is, therefore, $\sum_j(h_j-\sum_la^{0}_lh_l)\hat d_j$, whose maximum over~\eqref{eq:A4} is the right side of~\eqref{eq:headconst}. Theorem~\ref{thm:limit}(ii) completes the proof.
\end{proof}

\begin{proof}[Proof of Theorem~\ref{thm:clique}]
The four parts are proved in order.
\begin{enumerate}[label=\normalfont(\roman*), leftmargin=*]
\item Every principal block of a positive semidefinite matrix is positive semidefinite, so~\eqref{eq:C8} implies~\eqref{eq:C8p}. Every feasible point of $\Rc$, therefore, gives a feasible point of the clique relaxation with the same objective, and the clique value is at least $\rc\ge\pstar$.
\item A feasible point of the clique relaxation specifies the entries of $X$ on the pattern of the cliques, and every fully specified principal block $X[C]$ is positive semidefinite. For a chordal pattern whose maximal cliques are the blocks $C\in\mathcal C$, such a partial matrix has a positive semidefinite completion~\citep{grone1984positive}. The completion satisfies every constraint, since the constraints involve only specified entries, and has the same objective, so the clique value is at most $\rc$.
\item The proofs of Lemmas~\ref{lem:moments} to~\ref{lem:univ} use the interval diagonal of each lifted scalar, the trace bounds of the input and the positive semidefiniteness of the covariance of the pairs of variables that appear in one defect. The covariance of a group of variables is the Schur complement of the constant in the block $X[\{0\}\cup\text{group}]$, which is positive semidefinite when the group lies in one clique. The telescoping identity concerns first moments only. The proof of Theorem~\ref{thm:depth} uses nothing else.
\item The proof of Theorem~\ref{thm:limit} uses $\hat\Sigma$ through the diagonal entries of the lifted scalars, the covariances within the groups of the local cover condition and the input block. It also uses Proposition~\ref{prop:local}, whose proof rests on Theorem~\ref{thm:depth}, which holds for the clique relaxation by part~(iii), and on Lemma~\ref{lem:varcost}, which uses only the input block. In Step~2 of that proof, limit points of the scaled blocks are, therefore, feasible for the clique limit program, which gives part~(i) of Theorem~\ref{thm:limit}. The point that Step~3 constructs is defined block by block, with first moments shared between the blocks, and the block of each $C\in\mathcal C$, with the covariance $\rho^{2}\hat\Sigma[C]$, is positive semidefinite, since $\hat\Sigma[C]$ is. Every constraint involves second moments only within one block, so the point is feasible, which gives parts~(ii) and~(iii). Under the assumptions of part~(ii), the constraints of the limit program also involve only entries of the blocks, so a feasible point of the clique limit program completes to a feasible point of the dense limit program with the same objective, as in the proof of part~(ii).\qedhere
\end{enumerate}
\end{proof}

\end{appendices}

\bibliography{refs}

\end{document}